\documentclass[a4paper,fleqn]{cas-sc}

\usepackage{amsmath,amssymb,amsthm,mathtools,bm}
\usepackage{colonequals}
\usepackage{enumerate}
\usepackage{enumitem}
\usepackage{geometry}
\usepackage{hyperref}
\usepackage{graphicx}
\usepackage{mathtools}
\usepackage{xcolor}
\usepackage{csquotes}
\usepackage{nicefrac}
\usepackage[backend=biber, style=numeric-verb]{biblatex}
\theoremstyle{plain}
\newtheorem{thm}{Theorem}[section]
\newtheorem{prop}[thm]{Proposition}
\newtheorem{lem}[thm]{Lemma}
\newtheorem{cor}[thm]{Corollary}
\newtheorem{assumption}{Assumption}
\newtheorem{definition}[thm]{Definition}
\newtheorem{rem}[thm]{Remark}

\usepackage[nameinlink,noabbrev]{cleveref}

\crefname{thm}{\textup{Theorem}}{\textup{Theorems}}
\crefname{definition}{\textup{Definition}}{\textup{Definitions}}
\crefname{prop}{\textup{Proposition}}{\textup{Propositions}}
\crefname{assumption}{\textup{Assumption}}{\textup{Assumptions}}
\crefname{lem}{\textup{Lemma}}{\textup{Lemmas}}
\crefname{rem}{\textup{Remark}}{\textup{Remarks}}
\crefname{example}{\textup{Example}}{\textup{Examples}}
\crefname{cor}{\textup{Corollary}}{\textup{Corollaries}}
\crefname{subsection}{\textup{Subsection}}{\textup{Subsections}}
\crefname{section}{\textup{Section}}{\textup{Sections}}
\crefname{figure}{\textup{Figure}}{\textup{Figures}}
\crefname{table}{\textup{Table}}{\textup{Tables}}

\newcommand{\bH}{{\mathbf H}}
\newcommand{\bL}{{{\mathbf L}^\infty(Q_T)}}

\newcommand{\eps}{\varepsilon}
\newcommand{\Om}{\Omega}
\newcommand{\Gex}{{\Gamma_{\mathrm{exit}}}}
\newcommand{\Sgex}{{\Sigma_{\mathrm{exit}}}}
\newcommand{\Gwa}{{\Gamma_{\mathrm{wall}}}}
\newcommand{\Sgwa}{{\Sigma_{\mathrm{wall}}}}

\usepackage[normalem]{ulem}

\definecolor{DarkBlue}{rgb}{0,0,0.5}
\definecolor{DarkGreen}{rgb}{0,0.5,0}
\definecolor{DarkMagenta}{rgb}{0.83,0,0.67}
\definecolor{DarkOrange}{rgb}{0.83,0.33,0}
\definecolor{DarkRed}{rgb}{0.5,0,0}

\numberwithin{equation}{section}

\def\tsc#1{\csdef{#1}{\textsc{\lowercase{#1}}\xspace}}
\tsc{WGM}
\tsc{QE}

\begin{document}
\let\WriteBookmarks\relax
\def\floatpagepagefraction{1}
\def\textpagefraction{.001}

\shorttitle{}    

\shortauthors{}  

\title [mode = title]{Weak Well-Posedness for a Coupled Regularized Hughes-Type System on Polygonal Domains with Exit--Wall Junctions}  



%
\author[1,2]{N. E. I. Rached}[orcid=0009-0005-2756-357X]
\cormark[1]
\cortext[1]{Corresponding author}

\ead{rached.nour-el-islam@uni-konstanz.de}

\author[2]{S. Volkwein}[orcid=0000-0002-1930-1773]


\ead{Stefan.Volkwein@uni-konstanz.de}

\author[1]{D. Bohnet}[orcid=0000-0002-6504-1546]


\ead{dbohnet@htwg-konstanz.de}


\credit{}

\author[1]{R. Axthelm}[orcid=0009-0008-4679-6135]



\ead{rebekka.axthelm@htwg-konstanz.de}


\credit{}

\affiliation[1]{organization={HTWG Konstanz - University of Applied Sciences},
            addressline={Alfred-Wachtel-Str. 8}, 
            city={Konstanz},
          citysep={}, 
            postcode={78462}, 
            country={Germany}}

\affiliation[2]{organization={University of Konstanz},
            addressline={Universitaetsstr. 10}, 
            city={Konstanz},
          citysep={}, 
            postcode={78464}, 
            country={Germany}}



\begin{abstract}
We prove global weak well-posedness for a fully regularized Hughes-type model of pedestrian flow on a bounded convex polygon in two space dimensions. The system couples an advection--diffusion equation for the pedestrian density with a density-dependent viscously regularized eikonal equation. Exit and wall portions of the boundary are allowed to meet at genuine Dirichlet--Neumann junctions. After the Hopf--Cole transformation the eikonal equation reduces to a linear mixed elliptic problem; a uniform positive lower bound for the transformed solution and a weighted difference identity give an $H^1(\Omega)$ Lipschitz estimate for the potential with respect to the $L^2(\Omega)$ norm of the difference between nonnegative bounded densities. The mixed-corner geometry enters at the level of spatial regularity where polygonal elliptic theory identifies the fractional Sobolev regularity permitted by the junction angles and gives the corresponding spatial regularity of the regularized drift. For the density equation, the required estimates are uniform over all prescribed drifts bounded by $v_{\max}$; in particular, the $L^\infty$ control follows from a De Giorgi argument. These bounds allow the coupling to be closed by Schauder's fixed-point theorem, and the condition $f(\rho)=0$ when $\rho\geq \rho_{\max}$ recovers the invariant region $0\le\rho\le\rho_{\max}$. Finally, a global difference estimate gives quantitative continuous dependence on the initial density and the exit absorption coefficient, and in particular uniqueness. 
\end{abstract}




\maketitle

\noindent



\section{Introduction, related work and our new contribution}
\label{Section_1}

\paragraph{Introduction.} The model introduced by Hughes \cite{Hughes} describes the macroscopic flow of a pedestrian crowd by coupling the evolution of its density with a potential which determines a preferred direction towards the exits. The underlying idea is that the walking speed depends on the surrounding pedestrian density, while pedestrians seek to minimize their estimated travel time and avoid highly congested regions. A standard form of the model used in the mathematical literature is
\[
\partial_t\rho-\nabla\cdot\bigl(\rho f^2(\rho)\nabla\phi\bigr)=0,
\qquad
|\nabla\phi|=\frac{1}{f(\rho)},
\]
where $\rho=\rho(t,x)$ denotes the pedestrian density, $\phi=\phi(t,x)$ is the evacuation potential, and $f$ is a non-increasing speed--density function. As the density increases and $f(\rho)$ decreases, the travel cost $1/f(\rho)$ increases. As a consequence, the potential takes into account the current distribution of pedestrians and its gradient determines the preferred walking direction. Thus $\phi$ is not a prescribed potential. It changes with the density and has to be recomputed from the current crowd distribution, producing an instantaneous spatially nonlocal feedback. An interpretation of the potential as the instantaneous total travel cost to the destination is also given by Huang, Wong, Zhang, Shu, and Lam \cite{HuangWongZhangShuLam2009}.

This coupling characterizes Hughes' model and, at the same time, is one of its main analytical difficulties. Even when the travel cost is bounded, the eikonal potential is in general only Lipschitz continuous and its gradient may develop discontinuities along sets which themselves depend on the density. In a one-dimensional corridor with two exits, this difficulty appears through a turning point separating pedestrians moving towards the two different exits. Riemann-type solutions, existence results for particular classes of data, and particle approximations have been studied in \cite{DiFra1D,AmadoriGoatinRosini2014,DiFrancescoFagioliRosiniRusso2017,Markowich1D}, see also the survey \cite{DiFra-Survey}. More recently, Andreianov and Girard \cite{AndreianovGirard2024} obtained existence for a class of one-dimensional evacuation models by a topological fixed-point argument, including variants of the Hughes model and different behaviours at the exits.

\paragraph{Related work.} A classical way of making the coupled problem analytically more accessible is to regularize the eikonal equation, the density equation, or both. In the Hughes setting this approach already appears in the one-dimensional analysis of Di Francesco, Markowich, Pietschmann, and Wolfram \cite{Markowich1D}. Gomes and Velho \cite{GomesVelho2016} derived a priori estimates for sufficiently regular solutions with diffusion in the density equation, studied shock formation for inviscid radial solutions, and proposed a numerical method. Carlini, Festa, Silva, and Wolfram \cite{carlini2017semi} studied a regularized version with small diffusion and developed a semi-Lagrangian numerical scheme. Carrillo, Martin, and Wolfram \cite{CarrilloMartinWolfram2016} introduced a modified model in which pedestrians use localized information and the walking direction is smoothed. 

Related optimal-control and mean field game formulations have also been considered. Burger, Di Francesco, Markowich, and Wolfram \cite{BurgerDiFrancescoMarkowichWolfram2014} studied a mean field optimal-control formulation related to Hughes-type dynamics. Ghattassi and Masmoudi \cite{GhattassiMasmoudi2025} considered a generalized Hughes model with a nonseparable mean field game structure. In a periodic setting, they proved existence of weak solutions, uniqueness under a monotonicity condition, and a vanishing-viscosity result. Their potential satisfies a time-dependent Hamilton--Jacobi--Bellman equation, coupled to the density equation in a forward- backward system. Regularized Hughes-type systems have also been used in numerical exit-design problems; see \cite{alvarez2022optimal}.

More recently, Ennaji, Igbida, Jradi, and Urbano \cite{EnnajiIgbidaJradiUrbano2026} introduced a prediction--correction Hughes-type model coupling density-dependent route choice with a congestion correction. They established existence of variational solutions for the regularized congestion model and developed numerical schemes for both soft and hard congestion.

In two space dimensions, Colombo, Gokieli, and Rosini \cite{colombo2018modeling} considered a hyperbolic--elliptic crowd model inspired by Hughes and proved its well-posedness in the presence of walls, exits, and corners. Their potential is obtained from an elliptically regularized eikonal equation and depends on the geometry of the environment, independently of the pedestrian density. Their treatment of the mixed elliptic problem is closely related to part of the analysis used below. Gokieli and Szczepanczyk \cite{GokieliSzczepanczyk2020}
studied finite element schemes for an advection--diffusion model of pedestrian evacuation and established stability conditions for implicit and semi-implicit discretizations. Their analysis assumes the existence of a weak solution. Moreover, the concrete mixed eikonal problem considered there has a density-independent right-hand side. Gokieli \cite{Gokieli2023} subsequently investigated numerical evacuation dynamics using velocity fields obtained from mixed $p$-Poisson problems, combined with density-dependent walking speeds. These works address closely related advection--diffusion models, but do not establish the weak well-posedness of the density-dependent eikonal coupling considered here. In the present system, the potential responds to the current distribution of pedestrians, the density satisfies a prescribed absorbing total-flux condition at the exits, and the analysis accommodates the loss of elliptic regularity at genuine exit--wall junctions.

A particularly close analytical framework is the fully regularized model studied by Herzog, Pietschmann, and Winkler \cite{HerzogPietschmannWinkler2023}. Their system contains diffusion in the density equation, a viscously regularized eikonal equation, a regularized walking direction, and a density-proportional absorbing condition at the exits. Their principal objective is an optimal control problem in which the crowd is additionally influenced by attractive agents. Their analysis uses stronger regularity assumptions and, in the basic geometry, the door and wall parts of the boundary do not meet. The authors point out in \cite[Remark~2.1(ii)]{HerzogPietschmannWinkler2023} that in two dimensions this separation may be replaced by suitable conditions on the angles where the two boundary parts meet. Under their geometric assumptions, Herzog, Pietschmann, and Winkler \cite[Lemma~3.1(iii)]{HerzogPietschmannWinkler2023} prove that the $W^{2,2}(\Omega)$ distance between two potentials is controlled by the $L^2(\Omega)$ norm of the difference between the corresponding densities. In our polygonal setting, an obtuse exit--wall junction may prevent global $H^2(\Omega)$ regularity. The weighted estimate in \cref{thm:lipschitz-phi} gives the $H^1(\Omega)$ estimate needed for the coupling for every convex junction angle. 

\paragraph{Our new contribution.} The present paper studies the fully regularized coupling on a bounded convex polygon $\Omega\subset\mathbb R^2$ whose exit and wall parts consist of complete polygonal sides. The potential satisfies a Dirichlet condition on $\Gex$ and a Neumann condition on $\Gwa$, while the density satisfies a no-flux condition on the walls and a density-proportional absorbing condition on the exits, with a prescribed space--time dependent absorption coefficient. At a Dirichlet--Neumann junction of opening angle $\omega\in(0,\pi)$, the leading mixed corner exponent is $\lambda_0=\pi/(2\omega)$, see \cite{Grisvard1985}. In particular, an obtuse junction gives $\lambda_0<1$, so that global $H^2$ regularity may fail when the corresponding singular coefficient is nonzero. Thus viscosity in the eikonal equation does not remove the loss of regularity created by the exit--wall junctions.

The key estimate needed for the coupling is an $H^1$ stability estimate for the density-to-potential map. Using the Hopf--Cole transformation and a weighted identity for the difference of two potentials, we obtain Lipschitz dependence from $L^2(\Om)$ to $H^1(\Om)$ directly at the energy level. This part of the argument does not rely on the finer polygonal regularity. The corner analysis is used instead to determine the admissible spatial regularity of $\phi$ and $v_{\eta}$. More precisely, we obtain $\phi\in L^\infty(0,T;H^{1+s}(\Om))$ and $v_{\eta}\in L^2(0,T;H^s(\Omega;\mathbb R^2))$ for every admissible angle-dependent exponent $s$. Moreover, once the parabolic problem provides continuity of $\rho$ in $L^2(\Om)$, these estimates also yield continuity of the potential in time with values in $C^{0,\alpha}(\overline{\Om})$ for the admissible exponent $\alpha$

For a prescribed bounded drift, the density equation is treated by parabolic energy methods. What is needed for the fixed-point construction is a bound that does not depend on the particular frozen drift. This is provided by the parabolic energy estimate and a De Giorgi argument, as long as $|v|\leq v_{\max}$. Together with Aubin--Lions compactness, these uniform bounds allow us to close the coupling by Schauder's fixed-point theorem. The energy and De Giorgi estimates provide the $L^\infty$ control needed for the fixed-point argument, but they need not preserve the physical upper bound $\rho_{\max}$. At the fixed point, the congestion condition $f(\rho)=0$ for $\rho\ge\rho_{\max}$ yields the sharper invariant region $0\leq \rho \leq \rho_{\max}$ a.e. in $Q_T$. Finally, the same $H^1$ stability estimate for the potential can then be combined with the parabolic difference estimate to obtain quantitative continuous dependence on the initial density and the absorption coefficient. Uniqueness follows immediately when the data agree. Throughout the present paper, all regularization parameters remain fixed and positive. Removal of the direction regularization and the long-time evacuation behaviour are reserved for a separate study.

\paragraph{Outline of the paper.} \cref{sec:model-main} introduces the model, assumptions, and main result. \cref{sec:eikonal} treats the regularized eikonal problem, \cref{sec:parabolic} the density equation with prescribed drift, and \cref{sec:fixed-point} closes the coupling by a Schauder fixed-point argument and completes the proof of the main theorem through a quantitative continuous-dependence estimate and uniqueness. \cref{sec:conclusions} concludes with the extension to other polygonal geometries and directions for further work.
\section{Model, assumptions, and main result}
\label{sec:model-main}

Let $T>0$ and let $\Omega\subset\mathbb R^2$ be the walking region. We set $Q_T\colonequals(0,T)\times\Omega$, $\Sgex\colonequals(0,T)\times\Gex$, and $\Sgwa\colonequals(0,T)\times\Gwa$.

\begin{assumption}[Geometry]
\label{ass:geometry}
The set $\Omega\subset\mathbb R^2$ is a bounded convex polygon. Recall that convex sets are path connected and therefore connected. The boundary is divided into an exit part $\Gex$ and a wall part $\Gwa$, each consisting of a finite union of complete open sides of the polygon, with $|\Gex|>0$. More precisely,
\[
\partial\Omega = \overline{\Gex}\cup\overline{\Gwa},
\qquad
\Gex\cap\Gwa=\varnothing.
\]
Hence every change from an exit boundary condition to a wall boundary condition occurs at a polygonal vertex. The outward unit normal is denoted by $n$.
\end{assumption} 

Let $f$ denote the nonincreasing speed--density function.

\begin{assumption}[Speed--density relation]\label{ass:f}
There exist $\rho_{\max},v_{\max}>0$ such that
\[
f\in C^1([0,\infty))\cap W^{1,\infty}(0,\infty),
\qquad
0\le f\le v_{\max},
\qquad
f>0\ \text{on }[0,\rho_{\max}),
\qquad
f=0\ \text{on }[\rho_{\max},\infty).
\]
For example, $f(r)=v_{\max}(1-r/\rho_{\max})_+^2$ satisfies Assumption~\ref{ass:f}.
\end{assumption}

\begin{assumption}[Data]\label{ass:data}
The initial datum satisfies $\rho_0\in L^\infty(\Omega)$ and $0\le\rho_0\le\rho_{\max}$ a.e. in $\Omega$, where \enquote{a.e.} stands for \enquote{almost everywhere}. The absorption coefficient satisfies $\alpha_F\in L^\infty(\Sgex)$ and $\alpha_F\ge0$ a.e. on $\Sgex$.
\end{assumption}

\subsection{Coupled regularized system}
\label{Section_2.3}
Given the domain $\Omega$ and the data introduced above, the unknowns are the pedestrian density $\rho:Q_T\to\mathbb R$ and the potential $\phi:Q_T\to\mathbb R$. The potential determines the preferred walking direction and, together with the speed--density function $f$, defines the regularized drift $v_\eta$ entering the density equation.

\paragraph{Regularized eikonal equation.}
Fix $\eps_2,\delta>0$. For a.e. $t\in(0,T)$, the potential satisfies
\begin{align}\label{eq:eikonal-reg}
\left\{
\begin{aligned}
-\eps_2\Delta\phi(t,\cdot)+|\nabla\phi(t,\cdot)|^2
&=\frac{1}{f(\rho(t,\cdot))^2+\delta}
&&\text{in }\Omega,\\
\phi(t,\cdot)&=0&&\text{on }\Gex,\\
\partial_n\phi(t,\cdot)&=0&&\text{on }\Gwa.
\end{aligned}
\right.
\tag{E$_{\eps_2,\delta}$}
\end{align}

\begin{definition}[Weak solution of the semilinear eikonal problem]
\label{def:weak-eikonal}
Let $\rho\in L^\infty(\Omega)$ with $\rho\ge0$ a.e., set $c(x)\colonequals(f(\rho(x))^2+\delta)^{-1}$, and let $\widetilde V\colonequals\{v\in H^1(\Omega):v|_{\Gex}=0\}$. A function $\phi\in\widetilde V\cap L^\infty(\Omega)$ is a weak solution of \eqref{eq:eikonal-reg} if
\[
\varepsilon_2\int_\Omega\nabla\phi\cdot\nabla\psi\,dx +\int_\Omega|\nabla\phi|^2\psi\,dx = \int_\Omega c(x)\psi\,dx
\qquad
\forall\,\psi\in\widetilde V\cap L^\infty(\Omega).
\]
The Dirichlet condition is understood in the trace sense, while the wall condition is understood in the variational sense. The correspondence with the transformed linear mixed problem is established in Proposition~\ref{prop:Hopf-Cole-correspondence}.
\end{definition}
\paragraph{Regularized drift.}

Fix $\eta>0$ and define
\begin{align}\label{eq:drift}
v_\eta(t,x)
\colonequals
-f(\rho(t,x))
\frac{\nabla\phi(t,x)}
{\sqrt{|\nabla\phi(t,x)|^2+\eta^2}}
\qquad\text{f.a.a. }(t,x)\in Q_T.
\end{align}
where \enquote{f.a.a.} stands for \enquote{for almost all}. for measurable $\rho$ and strongly measurable $t\mapsto \phi(t)\in H^1(\Omega)$, the spatial gradient has a jointly measurable representative, so $v_{\eta}$ is measurable on $Q_T$. Lemma~\ref{lem:measurability} gives this property for the elliptic solution. Since $|\nabla\phi|/\sqrt{|\nabla\phi|^2+\eta^2}\le1$, \cref{ass:f} gives $|v_\eta|\le v_{\max}$ a.e. in $Q_T$, and therefore $v_\eta\in L^\infty(Q_T;\mathbb R^2)$ with $\|v_\eta\|_{L^\infty(Q_T)}\le v_{\max}$.

\paragraph{Parabolic density evolution.}
Fix $\eps_1>0$. The density equation, understood in the weak sense introduced in Section~\ref{sec:parabolic}, is
\begin{align}\label{eq:parabolic-linear}
\partial_t\rho
-\operatorname{div}\bigl(\eps_1\nabla\rho-\rho v_\eta\bigr)
=0
\qquad\text{in }Q_T.
\tag{P$_{\eps_1}$}
\end{align}
The flux boundary conditions are
\begin{align}\label{eq:parabolic-BC-linear}
(\rho v_\eta-\eps_1\nabla\rho)\cdot n&=0
&&\text{on }\Sgwa,
&
(\rho v_\eta-\eps_1\nabla\rho)\cdot n&=\alpha_F\rho
&&\text{on }\Sgex,
\tag{BC}
\end{align}
together with
\begin{align}\label{eq:parabolic-IC-linear}
\rho(0,\cdot)=\rho_0
\qquad\text{in }\Omega.
\tag{IC}
\end{align}

\subsection{Main result}
\label{subsec:main-theorem}

We can now state the main result of the paper.

\begin{thm}[Well-posedness for the coupled regularized system]
\label{thm:main}
Suppose that \cref{ass:geometry,ass:f,ass:data} hold, and fix $\varepsilon_1,\varepsilon_2,\delta,\eta>0$. Let $\omega_j$ denote the interior angles at the Dirichlet--Neumann junctions and set
\[
s^*\colonequals\min_j\frac{\pi}{2\omega_j},
\quad
\sigma^*\colonequals\min\{1,s^*\},
\]
with the convention $s^*=+\infty$ if there is no Dirichlet--Neumann junction. Then there exists a unique pair $(\rho,\phi)$ such that:
\begin{enumerate}
\item[\rm 1)]
$\phi\in C([0,T];H^1(\Omega))$ and, for a.e. $t\in(0,T)$, $\phi(t,\cdot)=\Phi(\rho(t,\cdot))$ is the unique weak solution of \eqref{eq:eikonal-reg} in the sense of Defintion~\ref{def:weak-eikonal};

\item[\rm 2)]
$\rho\in C([0,T];L^2(\Omega)) \cap L^2(0,T;H^1(\Omega))$, $\partial_t\rho\in L^2(0,T;(H^1(\Omega))')$, and $\rho$ is a weak solution of \eqref{eq:parabolic-linear} with the flux boundary conditions \eqref{eq:parabolic-BC-linear} and the initial condition \eqref{eq:parabolic-IC-linear};

\item[\rm 3)]
$0\le\rho\le\rho_{\max}$ a.e. in $Q_T$.
\end{enumerate}
The associated drift $v_\eta$ defined by \eqref{eq:drift} satisfies
\[
v_\eta\in L^\infty(Q_T;\mathbb R^2),
\qquad
\|v_\eta\|_{L^\infty(Q_T)}\le v_{\max}.
\]
Moreover, for every $0<s<\sigma^*$,
\[
\phi\in L^\infty(0,T;H^{1+s}(\Omega)),
\qquad
v_\eta\in L^2(0,T;H^s(\Omega;\mathbb R^2)),
\]
and
\[
\phi\in C([0,T];C^{0,\alpha}(\overline\Omega))
\qquad
\forall\,0<\alpha<\sigma^*.
\]
Finally, the coupled solution depends continuously on the initial density and the absorption coefficient. More precisely, let $(\rho_i,\phi_i)$ correspond to data $(\rho_{0,i},\alpha_{F,i})$ satisfying \cref{ass:data}, $i=1,2$, while the domain, its exit--wall decomposition, the speed--density function, and the regularization parameters are the same. Then
\begin{align}\label{eq:main-continuous dependence}
&\|\rho_1-\rho_2\|_{L^\infty(0,T;L^2(\Omega))}^2
+\varepsilon_1
\|\nabla(\rho_1-\rho_2)\|_{L^2(Q_T)}^2
\notag
+\|\phi_1-\phi_2\|_{C([0,T];H^1(\Omega))}^2
\notag\\
&\qquad\le
C\left(
\|\rho_{0,1}-\rho_{0,2}\|_{L^2(\Omega)}^2
+
\|\alpha_{F,1}-\alpha_{F,2}\|_{L^2(\Sgex)}^2
\right),
\end{align}
where $C>0$ depends only on the fixed geometry and boundary decomposition, $T$, the regularization parameters, $\rho_{\max}$, $v_{\max}$, and $\|f\|_{W^{1,\infty}(0,\infty)}$. In particular, for a fixed absorption coefficient, this gives quantitative continuous dependence on the initial density.
\end{thm}

The proof combines the elliptic analysis of Section~\ref{sec:eikonal} with the prescribed-drift parabolic theory of Section~\ref{sec:parabolic}. These results provide the stability, uniform bounds, and compactness needed to close the coupling by Schauder's fixed-point theorem in \cref{sec:fixed-point}. The invariant region and the quantitative continuous-dependence estimate are then obtained directly for the coupled solution. The additional spatial regularity of the potential and the drift follows from Corollary~\ref{cor:fractional-drift}, while Corollary~\ref{cor:potential-holder-time} gives continuity of the potential in time with values in $C^{0,\alpha}(\overline\Omega)$. 

\section{Analysis of the regularized eikonal equation}
\label{sec:eikonal}

We study the regularized eikonal equation for a fixed density. The Hopf--Cole transformation reduces the problem to a linear elliptic equation with mixed boundary conditions. The main estimates required later are the uniform positive lower bound and the $H^1$ stability of the density-to-potential map. The mixed-corner regularity relies on \cite{Grisvard1985} and is used separately to determine the available spatial regularity. Throughout this section, fix $\rho\in L^\infty(\Om)$ with $\rho\ge0$ a.e. in $\Omega$, and set $c(x)\colonequals(f(\rho(x))^2+\delta)^{-1}$. By \cref{ass:f},
\begin{align}\label{eq:c-bounds}
0<c_0\colonequals\frac{1}{v_{\max}^2+\delta}
\le c(x)\le\frac{1}{\delta}\equalscolon C_\delta .
\end{align}

\subsection{Hopf--Cole transform and linearized problem}
\label{subsec:linear}
The Hopf--Cole transformation is classical, see, for instance, \cite[Section~4.4.1]{EvansPde}. Its use for regularized eikonal equations with mixed boundary conditions appears, among others, in \cite[Section~4]{colombo2018modeling} and with a density-dependent right-hand side, in \cite[proof of Lemma~3.1]{HerzogPietschmannWinkler2023}. For the present problem, set $u\colonequals e^{-\phi/\eps_2}$. The Hopf--Cole transformation converts \eqref{eq:eikonal-reg} into
\begin{align}\label{eq:eikonal-linear}
\begin{cases}
-\eps_2^2\Delta u+c(x)u=0 & \text{in }\Omega,\\
u=1 & \text{on }\Gex,\\
\partial_nu=0 & \text{on }\Gwa.
\end{cases}
\tag{E$_{\mathrm{lin}}$}
\end{align}
The precise correspondence between the weak formulations of the two problems is established in Proposition~\ref{prop:Hopf-Cole-correspondence}. Set
\[
\widetilde V \colonequals \{v\in H^1(\Omega):v|_{\Gex}=0\},
\qquad
\|v\|_{\widetilde V} \colonequals \|\nabla v\|_{L^2(\Omega)}.
\]
Since $|\Gex|>0$, the Poincaré inequality gives
\[
{\|v\|}_{L^2(\Omega)}\le C_P\|\nabla v\|_{L^2(\Omega)}\qquad\forall v\in\widetilde V,
\]
so this norm is equivalent to the $H^1(\Omega)$ norm on $\widetilde V$. Writing $u=1+w$ with $w\in\widetilde V$, the weak formulation is
\begin{align}\label{eq:weak-form}
a(w,v)=\ell(v)
\qquad\forall\,v\in\widetilde V,
\tag{WF}
\end{align}
where
\[
a(w,v) \colonequals \eps_2^2\int_\Omega\nabla w\cdot\nabla v\,dx +\int_\Omega c(x)wv\,dx,
\qquad
\ell(v) \colonequals -\int_\Omega c(x)v\,dx.
\]

\begin{thm}[Well-posedness of the linearized problem]
\label{thm:linear-wellposed}
For every $\rho\in L^\infty(\Omega)$ with $\rho\ge0$ a.e., there exists a unique $w\in\widetilde V$ satisfying \eqref{eq:weak-form}. Consequently, $u=1+w$ is the unique weak solution of \eqref{eq:eikonal-linear}. Moreover,
\[
\|u\|_{H^1(\Omega)} \le C(\eps_2,\delta,\Omega),
\]
with a constant independent of $\rho$.
\end{thm}

\begin{proof}
For $w,v\in\widetilde V$, \eqref{eq:c-bounds} and the Poincaré inequality give
\[
|a(w,v)| \le \bigl(\eps_2^2+C_\delta C_P^2\bigr)
\|w\|_{\widetilde V}\|v\|_{\widetilde V},
\qquad
a(v,v)\ge\eps_2^2\|v\|_{\widetilde V}^2,
\qquad
|\ell(v)| \le C_\delta|\Omega|^{1/2}C_P\|v\|_{\widetilde V}.
\]
Thus the Lax--Milgram theorem gives a unique $w\in\widetilde V$. Taking $v=w$ in \eqref{eq:weak-form} yields
\[
\|w\|_{\widetilde V} \le \frac{C_\delta C_P|\Omega|^{1/2}}{\eps_2^2}.
\]
The Poincaré inequality and $u=1+w$ give the asserted uniform $H^1$ estimate.
\end{proof}

\subsection{Corner regularity and continuity up to the boundary}\label{subsec:corner}
We first recall briefly the origin of the mixed corner exponent. Let $P_j$ be a Dirichlet--Neumann junction of opening angle $\omega_j$. Near $P_j$, after a rigid motion, $\Omega$ coincides with the wedge
\[
K_{\omega_j} =\{(r,\theta):r>0,\ 0<\theta<\omega_j\},
\]
where we take $\theta=0$ on the Dirichlet side and $\theta=\omega_j$ on the Neumann side. Setting $w=u-1$, choose a smooth radial cutoff $\chi_j$ which is equal to one near $P_j$ and is supported in a sufficiently small neighbourhood of $P_j$. Then $W_j\colonequals\chi_j w$ satisfies a localized mixed  problem with $L^2$ right-hand side and homogeneous boundary conditions. The corresponding homogeneous wedge problem is
\[
-\Delta W=0 \quad\text{in }K_{\omega_j},
\qquad
W=0\quad\text{on }\theta=0,
\qquad
\partial_\theta W=0\quad\text{on }\theta=\omega_j.
\]
Looking for separated modes $W(r,\theta)=r^\lambda\Psi(\theta)$ yields
\[
\Psi''+\lambda^2\Psi=0,
\qquad
\Psi(0)=0,
\qquad
\Psi'(\omega_j)=0.
\] 
Hence, at a Dirichlet--Neumann junction of opening angle $\omega$, the mixed wedge problem has singular exponents
\[
\lambda_\nu=\frac{(2\nu+1)\pi}{2\omega},
\qquad
\nu=0,1,\ldots.
\]
Thus the leading exponent $\lambda_0=\pi/(2\omega)$ determines the possible loss of regularity at the junction. At a convex pure Dirichlet--Dirichlet or Neumann--Neumann corner, the first nonconstant exponent is $\pi/\omega>1$, so only mixed junctions can restrict the regularity below $H^2(\Omega)$. We now use Grisvard's polygonal theory to obtain the corresponding global fractional regularity.

\begin{thm}[Corner regularity for the Hopf--Cole variable]\label{thm:corner-regularity} Assume that $\Omega\subset\mathbb R^2$ is a bounded convex polygon as in \cref{ass:geometry}, and let $\{P_j\}_{j=1}^J$ denote the Dirichlet--Neumann junction corners of $\partial\Omega$, with interior angles
$
\omega_j\in(0,\pi).
$
Let $u\in H^1(\Omega)$ be the unique weak solution of \eqref{eq:eikonal-linear}. Set
\[
s^*\colonequals\min_j \frac{\pi}{2\omega_j},
\]
with the convention $s^*=+\infty$ if there is no Dirichlet--Neumann junction. Then for every $0<s<\min\{1,s^*\}$ one has
\[
u\in H^{1+s}(\Omega),
\qquad
\|u\|_{H^{1+s}(\Omega)}\le C_s,
\]
where $C_s$ depends only on $(\Omega,\varepsilon_2,c_0,C_\delta,s)$.
\end{thm}

\begin{proof}
Set $w\colonequals u-1\in\widetilde V$. From
\eqref{eq:eikonal-linear},
\[
-\Delta w = -\frac{c(x)}{\eps_2^2}(w+1) \equalscolon F
\qquad
\text{in }\mathcal D'(\Omega),
\]
with homogeneous Dirichlet condition on $\Gex$ and homogeneous Neumann condition on $\Gwa$. Since $c\in L^\infty(\Omega)$ and $u=w+1\in H^1(\Omega)$, one has $F\in L^2(\Omega)$. Fix $0<s<\min\{1,s^*\}$ and choose $p<2$ sufficiently close to $2$ such that
\begin{align}\label{eq:corner-p-choice}
2-\frac{2}{p}>s,
\end{align}
and such that $p$ avoids the exceptional values in \cite[Theorem~4.4.4.13]{Grisvard1985}. Since $\Omega$ is bounded, $F\in L^p(\Omega)$. Therefore \cite[Theorem~4.4.4.13]{Grisvard1985} applies to the homogeneous mixed problem satisfied by $w$ and gives a decomposition into a $W^{2,p}(\Omega)$ regular part and the finitely many admissible corner singular functions. At a Dirichlet--Neumann junction $P_j$ these have exponents
\[
\lambda_\nu^{(j)} = \frac{(2\nu+1)\pi}{2\omega_j},
\qquad
\nu=0,1,\ldots,
\]
whereas at a convex pure Dirichlet--Dirichlet or Neumann--Neumann corner the first nonconstant exponent is $\pi/\omega_j>1$. By \cite[Theorem~1.4.5.3]{Grisvard1985}, a corner mode $r^\lambda\psi(\theta)$ belongs locally to $H^{1+s}$ whenever $\lambda>s$. Hence all mixed singular terms belong to $H^{1+s}(\Omega)$ because $s<s^*$. Moreover, \eqref{eq:corner-p-choice} gives $W^{2,p}(\Omega)\hookrightarrow H^{1+s}(\Omega)$. Consequently
\[
u=w+1\in H^{1+s}(\Omega)
\qquad
\forall\,0<s<\min\{1,s^*\}.
\]
The estimate follows from the estimate in the polygonal decomposition together with the $H^1$ bound of Theorem~\ref{thm:linear-wellposed}.
\end{proof}

\begin{rem}[Junction angle and conditional sharpness]
\label{rem:corner-sharpness}
The exponent $s^*=\min_j\pi/(2\omega_j)$ describes the loss of spatial regularity caused by the exit--wall junctions. In particular, smaller mixed angles give larger admissible Sobolev exponents. If an obtuse junction satisfies $\omega_j\in(\pi/2,\pi)$ and the coefficient of its leading
nonpolynomial mode
\[
r^{\lambda_0^{(j)}}\sin(\lambda_0^{(j)}\theta),
\qquad
\lambda_0^{(j)}=\frac{\pi}{2\omega_j}\in(0,1),
\]
is nonzero, then this term prevents membership in $H^{1+s}(\Omega)$ for $s>\lambda_0^{(j)}$, and in particular prevents global $H^2$ regularity. At a right Dirichlet--Neumann junction, $\lambda_0=1$, but the corresponding mode is linear and is not an $H^2$ obstruction. This is a statement about spatial regularity. It does not order evacuation times or pointwise walking speeds. Consequences of the fractional regularity for the full regularized drift are recorded below.
\hfill$\Diamond$
\end{rem}

Since $\omega_j<\pi$ under Assumption~\ref{ass:geometry}, one has $s^*>1/2$. Thus Theorem~\ref{thm:corner-regularity} provides the continuity used below. The weighted $H^1$ stability estimate and the fixed-point argument do not require this refined threshold.

\begin{cor}[Hölder continuity]\label{cor:u-Hölder-continuous}
Under the assumptions of Theorem~\ref{thm:corner-regularity}, one has
\begin{align*}
u\in C^{0,\alpha}(\overline{\Omega})\qquad\forall\alpha\in(0,\sigma^*)\text{ with } \sigma^*\colonequals\min\{1,s^*\}\in \Big(\frac{1}{2},1\Big]
\end{align*}
\end{cor}

\begin{proof}
Fix $\alpha\in(0,\sigma^*)$ and choose $\alpha<s<\sigma^*$. Then $u\in H^{1+s}(\Omega)$ by Theorem~\ref{thm:corner-regularity}, and \cite[Theorem~1.4.5.2(f)]{Grisvard1985} gives $u\in C^{0,\alpha}(\overline\Omega)$.
\end{proof}
\subsection{Maximum principle bounds and a uniform positive lower bound}\label{subsec:bounds}

\begin{lem}[Maximum principle bounds]
\label{lem:positivity}
Let $u$ be the weak solution of \eqref{eq:eikonal-linear}, i.e.,
\begin{align}\label{eq:weak-form-u}
\eps_2^2\int_\Omega \nabla u\cdot\nabla v\,dx
+\int_\Omega c(x)uv\,dx=0
\qquad\forall\,v\in\widetilde V.
\end{align}
Then
\[
0\le u\le1 \qquad \text{a.e. in }\Omega.
\]
In particular, $\|u\|_{L^\infty(\Omega)}\le1$.
\end{lem}

\begin{proof}
For the upper bound, let $w\colonequals(u-1)_+$. Since $u=1$ on $\Gex$, one has $w\in\widetilde V$. Testing \eqref{eq:weak-form-u} with $w$ gives
\[
\eps_2^2\int_\Omega|\nabla w|^2\,dx+\int_\Omega c(x)(w^2+w)\,dx=0.
\]
Both terms are nonnegative, hence $w\equiv0$ in $\tilde V$ and therefore $u\le1$ a.e. in $\Omega$. For the lower bound, let $u^-\colonequals\max\{-u,0\}$. Again $u^-\in\widetilde V$, and testing \eqref{eq:weak-form-u} with $u^-$ gives
\[
-\eps_2^2\int_\Omega|\nabla u^-|^2\,dx  -\int_\Omega c(x)(u^-)^2\,dx=0.
\]
Hence $u^-\equiv0$, and the conclusion follows.
\end{proof}

\begin{lem}[Uniform positive lower bound]
\label{lem:uniform-lower}
Let $u$ be the weak solution of \eqref{eq:eikonal-linear}. Then there exists $m>0$, independent of $\rho$, such that
\[
0<m\le u(x)\le1 \qquad\forall\,x\in\overline\Omega.
\]
More precisely, $
m=\exp\left(-\frac{C_{\delta}}{\eps_2^2}\|\tau_{\Omega}\|_{L^\infty(\Omega)}\right)$, where $\tau_{\Omega}$ is the mixed torsion function solving
\[
-\Delta\tau_{\Omega}=1\quad\text{in }\Omega,\qquad \tau_{\Omega}=0\quad\text{on }\Gex,\qquad \partial_n\tau_{\Omega}=0\quad\text{on }\Gwa
\]
\end{lem}

\begin{proof}
The mixed torsion problem has a unique weak solution $\tau_{\Omega}\in\widetilde V$. Testing with its negative part gives $\tau_{\Omega}\geq 0$, while the mixed polygonal regularity established above yields $\tau_{\Omega}\in L^\infty(\Omega)$. Set 
\[
a\colonequals C_{\delta}/\eps_2^2,
\qquad
\underline u\colonequals e^{-a\tau_{\Omega}}
\]
Then $\underline u=1$ on $\Gex$. For every nonnegative $\zeta\in \widetilde V\cap L^\infty(\Omega)$, the function $\underline u\zeta$ belongs to $\widetilde V$ and is therefore admissible in the weak torsion equation. Using $\nabla\underline u=-a\underline u\nabla\tau_\Omega$, $\eps_2^2a=C_{\delta}$, and $c\leq C_{\delta}$ we obtain
\[
\eps_2^2 \int_{\Omega}\nabla\underline u\cdot\nabla\zeta\, dx+\int_{\Omega}c\, \underline u\, \zeta\, dx
=
\int_{\Omega}(c-C_{\delta})\underline u\, \zeta\, dx -\eps_2^2a^2\int_{\Omega}\underline u|\nabla\tau_{\Omega}|^2\zeta\, dx 
\leq 0,
\]
Hence $\underline u$ is a weak subsolution of the  equation satisfied by $u$. Since $(\underline u-u)_+\in\widetilde V\cap L^\infty(\Omega)$, taking $\zeta=(\underline u-u)_+$ in the difference of the two weak formulations yields
\[
\eps_2^2\|\nabla(\underline u-u)_+\|_{L^2(\Omega)}^2+\int_{\Omega}c|(\underline u-u)_+|^2\, dx\leq 0.
\]
Thus $\underline u\leq u$ a.e. in $\Omega$. Moreover, since $\tau_{\Omega}\geq0$ we have 
\[
u(x)\geq \underline u(x)
\geq
\exp\left(-\frac{C_{\delta}}{\eps_2^2}\|\tau_{\Omega}\|_{L^\infty(\Omega)}\right)\eqqcolon m
> 0
\]
a.e. in $\Omega$. Together with Lemma~\ref{lem:positivity} and the continuity from Corollary~\ref{cor:u-Hölder-continuous}, this gives
\[
0<m\le u(x)\le1 \qquad\forall\,x\in\overline\Omega.
\]
\end{proof}

\subsection{Transfer of regularity from $u$ to $\phi$}\label{subsec:gradphi}

\begin{thm}[Transfer of Sobolev regularity from $u$ to $\phi$]
\label{rem:BM-composition}
Let $0<s<1$ and set $\phi\colonequals-\eps_2\log u$. Then
\[
u\in H^{1+s}(\Omega)
\quad\Longrightarrow\quad
\phi\in H^{1+s}(\Omega).
\]
Moreover, if $u\in C^{0,\alpha}(\overline\Omega)$, then $\phi\in C^{0,\alpha}(\overline\Omega)$, and $\nabla\phi=-\eps_2\nabla u/u$ a.e. in $\Omega$.
\end{thm}

\begin{proof}
By Lemma~\ref{lem:uniform-lower}, $m\le u\le1$. Choose $\widetilde\Phi\in C_c^\infty(\mathbb R)$ with $\widetilde\Phi(0)=0$ such that $\widetilde\Phi(t)=-\eps_2\log t$ for $t\in[m/2,1]$. Then $\phi=\widetilde\Phi(u)$. By the continuation property \cite[Theorem~1.4.3.1]{Grisvard1985} and a smooth cutoff, $u$ admits a compactly supported extension $U\in H^{1+s}(\mathbb R^2)$. In dimension two,
\[
H^{1+s}(\mathbb R^2)\hookrightarrow W^{1,q_s}(\mathbb R^2),
\qquad
q_s=\frac{2}{1-s}\ge2(1+s).
\]
Since $U$ has compact support, $U\in W^{1,2(1+s)}(\mathbb R^2)$. Hence \cite[Theorem~1.1']{BrMiroGagliardoNirenberg} gives $\widetilde\Phi(U)\in H^{1+s}(\mathbb R^2)$, and restriction to $\Omega$ yields $\phi\in H^{1+s}(\Omega)$. Finally, $-\eps_2\log$ is Lipschitz on $[m,1]$, which gives the Hölder assertion, while the Sobolev chain rule gives $\nabla\phi=-\eps_2\nabla u/u$ a.e.

For later use, we also record that the fractional bound is uniform with respect to the density. Fix $0<s<\min\{1,s^*\}$ and choose $s<\widehat s<\min\{1,s^*\}$. Theorem~\ref{thm:corner-regularity} gives a density-independent bound for $u$ in $H^{1+\widehat s}(\Omega)$. Since $H^{1+\widehat s}(\Omega)\Subset H^{1+s}(\Omega)$, the family of these solutions is relatively compact in $H^{1+s}(\Omega)$. The preceding argument also gives continuity of $u\mapsto\widetilde\Phi(u)$ in this space. Consequently, $\|\phi\|_{H^{1+s}(\Omega)}\le C_s,$ where $C_s$ is independent of the density.
\end{proof}

We now verify the correspondence between the two weak formulations. The proof uses the Sobolev chain rule, see \cite[Lemma~7.5]{GT}, together with the positive lower bound from Lemma~\ref{lem:uniform-lower}.
\begin{prop}[Hopf--Cole correspondence]
\label{prop:Hopf-Cole-correspondence}
Let $u\in H^1(\Omega)$ be the weak solution of \eqref{eq:eikonal-linear}. Then $\phi\colonequals-\eps_2\log u$ is a weak solution of \eqref{eq:eikonal-reg} in the sense of Definition~\ref{def:weak-eikonal}. Conversely, if $\phi$ is a weak solution of \eqref{eq:eikonal-reg} in the sense of Definition~\ref{def:weak-eikonal}, then $u\colonequals e^{-\phi/\eps_2}$ is the weak solution of \eqref{eq:eikonal-linear}. Consequently, the regularized eikonal problem has a unique weak solution in $\widetilde V\cap L^\infty(\Omega)$, and
\[
0\le\phi\le-\eps_2\log m
\qquad
\text{a.e. in }\Omega,
\]
where $m>0$ is the constant in Lemma~\ref{lem:uniform-lower}.
\end{prop}

\begin{proof}
By Lemmas~\ref{lem:positivity} and \ref{lem:uniform-lower}, we have $m\le u\le1$ and $u\in L^\infty(\Omega)$. Hence $t\mapsto-\eps_2\log t$ is Lipschitz on $[m,1]$, and therefore $\phi=-\eps_2\log u\in H^1(\Omega)\cap L^\infty(\Omega)$ with
\begin{align}
    \label{Eq:GradPhi}
    \nabla\phi=-\eps_2\frac{\nabla u}{u}\qquad\text{a.e. in }\Omega.
\end{align}
Moreover, $u=1$ on $\Gex$, so $\phi=0$ on $\Gex$. Let $\psi\in\widetilde V\cap L^\infty(\Omega)$ and set $\eta\colonequals\psi/u$. Since $u\ge m>0$, $1/u\in H^1(\Omega)\cap L^\infty(\Omega)$, hence $\eta\in\widetilde V$. Using $\eta$ as a test function in \eqref{eq:weak-form-u} gives
\[
\eps_2^2 \int_\Omega\nabla u\cdot\nabla\left(\frac{\psi}{u}\right)\,dx + \int_\Omega c(x)\psi\,dx =0.
\]
Using \eqref{Eq:GradPhi} we obtain
\[
\eps_2\int_\Omega\nabla\phi\cdot\nabla\psi\,dx + \int_\Omega|\nabla\phi|^2\psi\,dx = \int_\Omega c(x)\psi\,dx.
\]
Thus $\phi$ is a weak solution of \eqref{eq:eikonal-reg}. Conversely, let $\phi\in\widetilde V\cap L^\infty(\Omega)$ be a weak solution and set $u\colonequals e^{-\phi/\eps_2}$. Since $\phi$ is bounded, the exponential is Lipschitz on its range, and the Sobolev chain rule gives
\[
u\in H^1(\Omega)\cap L^\infty(\Omega),
\qquad
\nabla u=-\frac{u}{\eps_2}\nabla\phi \quad\text{a.e. in }\Omega.
\]
Since $\phi=0$ on $\Gex$, one has $u=1$ there. Let $\eta\in\widetilde V\cap L^\infty(\Omega)$ and set $\psi\colonequals u\eta$. Then $\psi\in\widetilde V\cap L^\infty(\Omega)$ and it is admissible in Definition~\ref{def:weak-eikonal}. Using $\nabla(u\eta)=u\nabla\eta+\eta\nabla u$ and $\nabla u=-(u/\eps_2)\nabla\phi$, the terms containing $|\nabla\phi|^2u\eta$ cancel and we obtain
\begin{align}
    \label{Eq:IntIdent}
    \eps_2^2\int_\Omega\nabla u\cdot\nabla\eta\,dx+\int_\Omega c(x)u\eta\,dx=0\qquad\forall\,\eta\in\widetilde V\cap L^\infty(\Omega).
\end{align}
Since $\widetilde V\cap L^\infty(\Omega)$ is dense in $\widetilde V$, \eqref{Eq:IntIdent} holds for all $\eta\in\widetilde V$. Thus $u$ is the weak solution of
\eqref{eq:eikonal-linear}.

Uniqueness of the linear problem identifies $u$ with the solution constructed in Theorem~\ref{thm:linear-wellposed}. Hence Lemmas~\ref{lem:positivity} and \ref{lem:uniform-lower} give $m\le u\le1$, which yields the stated bounds for $\phi$ and proves uniqueness in the bounded weak-solution class.
\end{proof}
\begin{lem}[Energy identity for the eikonal potential]
\label{lem:potential-energy}
Let $\phi$ be the weak solution of \eqref{eq:eikonal-reg} and let $u=e^{-\phi/\eps_2}$. Then
\begin{align}\label{eq:potential-energy}
\int_\Omega |\nabla\phi|^2\,dx = \int_\Omega c(x)(1-u)\,dx \le \frac{|\Omega|}{\delta}.
\end{align}
Consequently,
\begin{align}\label{eq:potential-H1-bound}
\|\phi\|_{H^1(\Omega)}^2 
\le 
(1+C_P^2)\frac{|\Omega|}{\delta}.
\end{align} 
\end{lem}

\begin{proof}
Since $u=1$ on $\Gex$ and $0<u\le1$, the function $1-u$ belongs to $\widetilde V\cap L^\infty(\Omega)$. Moreover,
\[
\nabla(1-u)=\frac{u}{\eps_2}\nabla\phi.
\]
Using the test function $\psi=1-u$ in Definition~\ref{def:weak-eikonal} gives
\[
\int_\Omega u|\nabla\phi|^2\,dx
+
\int_\Omega(1-u)|\nabla\phi|^2\,dx
=
\int_\Omega c(x)(1-u)\,dx,
\]
which is \eqref{eq:potential-energy}. Since $c\le1/\delta$ and $0\le1-u\le1$, the asserted bound follows. Finally, the Poincaré inequality on $\widetilde V$ gives \eqref{eq:potential-H1-bound}.
\end{proof}

\begin{rem}
Although \eqref{eq:potential-H1-bound} is uniform with respect to $\eps_2$, it is only an a priori estimate and should not be confused with a vanishing-viscosity result. Weak $H^1$ convergence is not sufficient to identify the limit of the quadratic term $|\nabla\phi|^2$, and the boundary condition selected as $\eps_2\downarrow0$ also requires a separate analysis.
\hfill$\Diamond$
\end{rem}

\subsection{Stability and time-dependence of the potential}
\label{subsec:lipschitz}

\begin{thm}[Lipschitz stability of the eikonal potential]
\label{thm:lipschitz-phi}
Let $\rho_1,\rho_2\in L^\infty(\Omega)$ satisfy $\rho_i\ge0$ a.e., and let $\phi_i$ be the corresponding weak solutions of \eqref{eq:eikonal-reg}. Then there exists an $L_\phi>0$, depending only on $\eps_2$, $\delta$, $\Omega$, and $\|f\|_{W^{1,\infty}(0,\infty)}$, such that
\[
\|\phi_1-\phi_2\|_{H^1(\Omega)}
\le
L_\phi\|\rho_1-\rho_2\|_{L^2(\Omega)}.
\]
In particular, this estimate does not require the refined corner regularity of Theorem~\ref{thm:corner-regularity}.
\end{thm}

\begin{proof}
Set $c_i(x)\colonequals (f(\rho_i(x))^2+\delta)^{-1}$ and $u_i\colonequals e^{-\phi_i/\eps_2}.$
The function
$r\mapsto(f(r)^2+\delta)^{-1}$ is globally Lipschitz on
$[0,\infty)$. Indeed,
\[
\left|\frac{d}{dr}\frac{1}{f(r)^2+\delta}\right|
=
\frac{2|f(r)f'(r)|}{(f(r)^2+\delta)^2}
\le
\frac{2v_{\max}\|f'\|_{L^\infty(0,\infty)}}{\delta^2}
\equalscolon L_c.
\]
Hence
\begin{align}\label{eq:c-lipschitz}
\|c_1-c_2\|_{L^2(\Omega)}
\le
L_c\|\rho_1-\rho_2\|_{L^2(\Omega)}.
\end{align}
Set $W\colonequals\phi_1-\phi_2$ and $a\colonequals u_1u_2$. By Lemmas~\ref{lem:positivity} and \ref{lem:uniform-lower}, $m^2\le a\le 1 \quad\text{a.e. in }\Omega.$ Let $\zeta\in\widetilde V\cap L^\infty(\Omega)$. Use $u_2\zeta$ as a test function in the weak equation for $u_1$ and $u_1\zeta$ in the weak equation for $u_2$, and subtract the two identities. The terms containing $\nabla u_1\cdot\nabla u_2$ cancel, giving
\[
\eps_2^2 \int_\Omega\bigl(u_2\nabla u_1-u_1\nabla u_2\bigr) \cdot\nabla\zeta\,dx
+
\int_\Omega(c_1-c_2)a\zeta\,dx=0.
\]
Since $u_2\nabla u_1-u_1\nabla u_2 = -\frac{a}{\eps_2}\nabla W,$ we obtain
\begin{align}\label{eq:weighted-potential-difference}
\eps_2\int_\Omega a\nabla W\cdot\nabla\zeta\,dx
=
\int_\Omega a(c_1-c_2)\zeta\,dx.
\end{align}
Both sides are continuous on $\widetilde V$, and therefore the identity extends by density to every $\zeta\in\widetilde V$. Taking $\zeta=W$ in \eqref{eq:weighted-potential-difference} and using $m^2\le a\le1$ together with the Poincar\'e inequality gives
\[
\eps_2m^2\|\nabla W\|_{L^2(\Omega)}^2
\le
\|c_1-c_2\|_{L^2(\Omega)} \|W\|_{L^2(\Omega)}
\le
C_P \|c_1-c_2\|_{L^2(\Omega)}\|\nabla W\|_{L^2(\Omega)}.
\]
Hence
\[
\|W\|_{H^1(\Omega)}
\le
\frac{C_P\sqrt{1+C_P^2}}{\eps_2m^2} \|c_1-c_2\|_{L^2(\Omega)}.
\]
Combining this with \eqref{eq:c-lipschitz} proves the result.
\end{proof}

\begin{cor}[Monotonicity with respect to the density]
\label{cor:potential-monotonicity}
If $0\le\rho_1\le\rho_2$ a.e. in $\Omega$, then
\[
\Phi(\rho_1)\le\Phi(\rho_2) \qquad\text{a.e. in }\Omega.
\]
\end{cor}

\begin{proof}
Since $f$ is nonincreasing, we have $c_1\le c_2$. Taking $\zeta=(\phi_1-\phi_2)_+$ in \eqref{eq:weighted-potential-difference} gives
\[
\eps_2m^2 \|\nabla(\phi_1-\phi_2)_+\|_{L^2(\Omega)}^2 \le0.
\]
The Poincaré inequality therefore yields $(\phi_1-\phi_2)_+=0$.
\end{proof}

\subsection{Measurability of the elliptic solution operator}
\label{subsec:measurability}

For the coupled problem, the elliptic equation is solved for almost every time with the density $\rho(t,\cdot)$ frozen. We therefore verify that $\phi(t)=\Phi(\rho(t))$ defines a strongly measurable $H^1(\Omega)$ valued map with a uniform bound in time.

\begin{lem}[Measurability of the eikonal solution map]
\label{lem:measurability}
Let $\rho\in L^2(0,T;L^2(\Omega))\cap L^\infty(Q_T)$ with $\rho\ge0$ a.e., and let $\phi(t)=\Phi(\rho(t))$ for a.e. $t\in(0,T)$. Then $t\mapsto\phi(t)$ is strongly measurable as an $H^1(\Omega)$ valued map and $\phi\in L^\infty(0,T;H^1(\Omega))$ holds true.
\end{lem}

\begin{proof}
Set $M\colonequals\|\rho\|_{L^\infty(Q_T)}$ and $\mathcal K_M\colonequals\{\rho\in L^2(\Omega):0\le\rho\le M\ \text{a.e. in }\Omega\}.$
By Theorem~\ref{thm:lipschitz-phi}, $\Phi:\mathcal K_M\to H^1(\Omega)$ is Lipschitz and therefore continuous. Since $\rho\in L^2(0,T;L^2(\Omega))$, the map $t\mapsto\rho(t)$ has a strongly measurable representative. By the characterization of strong measurability \cite[Appendix~E.5]{EvansPde}, there exists a sequence $\{\rho_n\}_n\subset\mathcal K_M$ of  simple functions $\rho_n$ satisfying
\[
\rho_n(t)\to\rho(t)
\qquad\text{in }L^2(\Omega)
\quad\text{f.a.a. }t\in(0,T).
\]
Hence $\phi_n(t)\colonequals\Phi(\rho_n(t))$ is an $H^1(\Omega)$ valued simple function and
\[
\|\phi_n(t)-\phi(t)\|_{H^1(\Omega)}
\le
L_\phi \|\rho_n(t)-\rho(t)\|_{L^2(\Omega)}
\stackrel{n\to\infty }{\longrightarrow}0\quad\text{f.a.a. }t\in(0,T)
\]
Thus $t\mapsto\phi(t)$ is strongly measurable. Finally, Lemma~\ref{lem:potential-energy} gives, for a.e. $t$,
\[
\|\phi(t)\|_{H^1(\Omega)}^2
\le
(1+C_P^2)\frac{|\Omega|}{\delta},
\]
and therefore $\phi\in L^\infty(0,T;H^1(\Omega))$.
\end{proof}

The Lipschitz estimate also transfers the $L^2(\Omega)$ time continuity of the density directly to the potential. Thus, once the parabolic problem gives $\rho\in C([0,T];L^2(\Omega))$, we obtain $\phi\in C([0,T];H^1(\Omega))$. This is a direct consequence of Theorem~\ref{thm:lipschitz-phi}.

\begin{cor}[Time continuity of the potential]
\label{cor:potential-time-continuity}
Let $\rho\in C([0,T];L^2(\Omega))$ and assume that $0\le\rho\le M$ a.e. in $Q_T$ for some $M>0$. Then
\[
\phi(t)\colonequals\Phi(\rho(t)) \in C([0,T];H^1(\Omega)).
\]
\end{cor}

\begin{proof}
By Theorem~\ref{thm:lipschitz-phi}, for every $s,t\in[0,T]$, we have
\[
\|\phi(t)-\phi(s)\|_{H^1(\Omega)}
\le
L_\phi\|\rho(t)-\rho(s)\|_{L^2(\Omega)}
\]
Consequently, the right-hand side tends to zero as $t\to s$, since $\rho\in C([0,T];L^2(\Omega))$.
\end{proof}

\begin{cor}[Space--time continuity of the potential]
\label{cor:potential-holder-time}
Let $\rho\in C([0,T];L^2(\Omega))\cap L^\infty(Q_T),$ $\rho\ge0,$ and let $\phi(t)\colonequals\Phi(\rho(t)).$ Set $\sigma^*\colonequals\min\{1,s^*\}.$ Then
\[
\phi\in C([0,T];C^{0,\alpha}(\overline\Omega))
\qquad
\forall\alpha\in(0,\sigma^*).
\]
\end{cor}

\begin{proof}
Fix $0<\alpha<r<s<\sigma^*$. Since $\rho\in C([0,T];L^2(\Omega))$ and $0\le\rho\le M$ a.e. in $Q_T$, the bound $0\le\rho(t)\le M$ holds for every $t\in[0,T]$ for the continuous $L^2$ representative. Hence Theorem~\ref{thm:corner-regularity} and Theorem~\ref{rem:BM-composition} give
\[
\sup_{t\in[0,T]}\|\phi(t)\|_{H^{1+s}(\Omega)}\le C_s.
\]
On the other hand, Corollary~\ref{cor:potential-time-continuity} gives $\phi\in C([0,T];H^1(\Omega)).$ For $t,\tau\in[0,T]$, interpolation between $H^1(\Omega)$ and $H^{1+s}(\Omega)$ yields
\[
\|\phi(t)-\phi(\tau)\|_{H^{1+r}(\Omega)}
\le
C \|\phi(t)-\phi(\tau)\|_{H^1(\Omega)}^{1-r/s} \|\phi(t)-\phi(\tau)\|_{H^{1+s}(\Omega)}^{r/s}.
\]
Using the uniform $H^{1+s}$ bound,
\[
\|\phi(t)-\phi(\tau)\|_{H^{1+r}(\Omega)}
\le
C_s \|\phi(t)-\phi(\tau)\|_{H^1(\Omega)}^{1-r/s}.
\]
The right-hand side tends to zero as $t\to\tau$, and therefore $\phi\in C([0,T];H^{1+r}(\Omega)).$ Since, in dimension two,
$H^{1+r}(\Omega)\hookrightarrow C^{0,\alpha}(\overline\Omega)$ for $\alpha<r,$ the conclusion follows.
\end{proof}

\subsection{Consequences of the spatial regularity}
\label{subsec:regularity-consequences}

We next transfer the fractional spatial regularity to the full drift. We first record the elementary Lipschitz property of the regularized normalization.

\begin{lem}[Lipschitz property of the regularized normalization]
\label{lem:Lip-Geta}
Fix $\eta>0$ and define
\[
G_\eta:\mathbb R^2\to\mathbb R^2,
\qquad
G_\eta(p)\colonequals \frac{p} {\sqrt{|p|^2+\eta^2}}.
\]
Then $|G_\eta(p)|\le1\quad\forall\,p\in\mathbb R^2,$ and $|G_\eta(p)-G_\eta(q)|\le\frac1\eta|p-q|\quad \forall\,p,q\in\mathbb R^2.$
\end{lem}

\begin{proof}
The first bound is immediate. For the second, note that $G_\eta(p)=\nabla\sqrt{|p|^2+\eta^2}.$ Moreover, for every $\xi\in\mathbb R^2$,
\[
0 \le \big(\nabla^2\sqrt{|p|^2+\eta^2}\,\xi\big)\cdot\xi
=
\frac{(|p|^2+\eta^2)|\xi|^2-(p\cdot\xi)^2} {(|p|^2+\eta^2)^{3/2}}
\le
\frac1\eta|\xi|^2.
\]
Hence $\|DG_\eta(p)\|_{\mathrm{op}} \le\frac1\eta,$ and the Lipschitz estimate follows from the mean value theorem.
\end{proof}

\begin{cor}[Fractional regularity of the regularized drift]
\label{cor:fractional-drift}
Let $\rho\in L^\infty(Q_T)\cap L^2(0,T;H^1(\Omega))$, $\rho\ge0,$ and let $\phi(t)=\Phi(\rho(t))$. Set $\sigma^*\colonequals\min\{1,s^*\}.$
Then, for every $0<s<\sigma^*$,
\[
\phi\in L^\infty(0,T;H^{1+s}(\Omega))
\]
and the regularized drift $v_\eta=-f(\rho)G_\eta(\nabla\phi), \quad G_\eta(p)=p/(|p|^2+\eta^2)^{1/2},$ satisfies
\[
v_\eta \in L^2(0,T;H^s(\Omega;\mathbb R^2)).
\]
\end{cor}
Before the proof, let us first recall that for $0<s<1$, the Gagliardo seminorm is given by
\[
[z]_{H^s(\Omega)}^2 \colonequals \int_\Omega\int_\Omega \frac{|z(x)-z(y)|^2}{|x-y|^{2+2s}} \,dx\,dy,
\]
with the same notation componentwise for vector valued functions.
\begin{proof}
Theorems~\ref{thm:corner-regularity} and
\ref{rem:BM-composition} give, uniformly for a.e. $t$, $\phi(t)\in H^{1+s}(\Omega).$ The corresponding $H^{1+s}$ valued map is strongly measurable. Indeed, the right-hand side $-c(t)u(t)/\eps_2^2$ of the homogeneous mixed problem for $u(t)-1$ is strongly measurable, and the polygonal solution operator used in Theorem~\ref{thm:corner-regularity} is continuous into $H^{1+s}(\Omega)$. The composition argument then gives the same measurability for $\phi$. For a.e. $t$ and $x,y\in\Omega$, using $|G_\eta|\le1$ and Lemma~\ref{lem:Lip-Geta},
\[
|v_\eta(t,x)-v_\eta(t,y)| \le L_f|\rho(t,x)-\rho(t,y)|+\frac{v_{\max}}{\eta}|\nabla\phi(t,x)-\nabla\phi(t,y)|,
\]
where $L_f=\|f'\|_{L^\infty(0,\infty)}$. Hence, by the Gagliardo seminorm
\begin{align}\label{eq:fractional-drift-estimate}
[v_\eta(t)]_{H^s(\Omega)}
\le
L_f[\rho(t)]_{H^s(\Omega)}
+
\frac{v_{\max}}{\eta}[\nabla\phi(t)]_{H^s(\Omega)}.
\end{align}
Since $H^1(\Omega)\hookrightarrow H^s(\Omega)$, $\rho\in L^2(0,T;H^1(\Omega))$, and $\phi\in L^\infty(0,T;H^{1+s}(\Omega))$, integration in time gives the result. The $L^2$ part of the drift norm follows from $|v_\eta|\le v_{\max}$.
\end{proof}

This section provides, for a given density, the regularized eikonal potential and therefore the associated bounded drift field. In the following section we freeze this drift and study the resulting linear parabolic equation for the density. The coupling through $v_\eta$ will be reintroduced later in the fixed-point argument.

\section{The parabolic equation with prescribed drift}
\label{sec:parabolic}

In this section we study the density equation with a \emph{prescribed} bounded drift. In the coupled problem this drift will be the regularized field $v_\eta(t,x)$ introduced in Section~\ref{sec:model-main}, but here we only use the uniform bound $v\in \bL\colonequals L^\infty(Q_T;\mathbb{R}^2)$, $\|v\|_\bL\le v_{\max}$. We retain the notation $\alpha_F$ introduced in Section~\ref{sec:model-main}, with $\alpha_F\in L^\infty(\Sgex)$ and $\alpha_F\ge0$. Given $\varepsilon_1>0$ and initial data $\rho_0\in L^2(\Omega)$, we consider the problem \eqref{eq:parabolic-linear}, \eqref{eq:parabolic-BC-linear}, and \eqref{eq:parabolic-IC-linear}, with the coupled drift $v_\eta$ replaced by the prescribed field $v$. We work with the standard Hilbert triplet
\[
V\colonequals H^1(\Omega)
\subset 
H\colonequals L^2(\Omega)\equiv H'
\subset
V'\colonequals (H^1(\Omega))',
\]
and set $\bH\colonequals H\times H$. Recall that $L^2(Q_T)\simeq L^2(0,T;H)$ holds true. Since $\Omega$ is a bounded Lipschitz domain, $V$ and $H$ are separable Hilbert spaces and the embedding $V\hookrightarrow H$ is compact and dense. Moreover, the trace operator $V\longrightarrow L^2(\partial\Omega)$ is continuous.
\begin{definition}[Weak formulation]
A function
\[
\rho\in L^2(0,T;V),
\qquad
\partial_t\rho\in L^2(0,T;V')
\]
is a weak solution of \eqref{eq:parabolic-linear}, \eqref{eq:parabolic-BC-linear}, and \eqref{eq:parabolic-IC-linear} if \begin{align}\label{eq:weak-form-linear}
\int_0^T\langle\partial_t\rho,\psi\rangle\,dt
+\iint_{Q_T}
\bigl(\varepsilon_1\nabla\rho-\rho v\bigr)\cdot\nabla\psi\,dx\,dt
+\int_0^T\int_{\Gex}\alpha_F\rho\psi\,dS\,dt
=0
\end{align}
for every $\psi\in L^2(0,T;V)$, and
\[
\rho(0)=\rho_0 \qquad\text{in }H.
\]
Here $\langle\cdot\,,\cdot\rangle$ denotes the duality bracket between $V'$ and $V$.
\end{definition}
The stated energy regularity implies $\rho\in C([0,T];H)$ by \cite[Theorem~7.100]{salsa}. Hence the initial condition in the definition is well defined in $H$.

\begin{rem}[Mass balance identity]
Let \(\rho\) be a solution to \eqref{eq:weak-form-linear}. Since \(1\in V\), for every $\zeta\in C_c^\infty(0,T)$ we may take $\psi(t,x)=\zeta(t)$ in \eqref{eq:weak-form-linear}. We obtain
\begin{align}\label{eq:mass-balance}
\frac{d}{dt}\int_\Omega \rho(t,x)\,dx
=
-\int_{\Gex}\alpha_F(t,x)\rho(t,x)\,dS
\end{align}
in the sense of distributions on $(0,T)$. Since the trace of $\rho$ belongs to $L^2(\Sgex)$ and $\alpha_F\in L^\infty(\Sgex)$, the exit rate belongs to $L^1(0,T)$.
Consequently,
\[
t\longmapsto\int_\Omega\rho(t,x)\,dx
\]
is absolutely continuous, and
\begin{align}\label{eq:mass-balance-int}
\int_\Omega\rho(t,x)\,dx
=
\int_\Omega\rho_0(x)\,dx - \int_0^t\int_{\Gex} \alpha_F(s,x)\rho(s,x)\,dS\,ds
\end{align}
for every $t\in[0,T]$. Once $\rho\ge0$ has been established, the total mass is therefore nonincreasing.
\end{rem}

\begin{thm}[Existence of a weak solution for prescribed drift]
\label{thm:weak-existence-linear}
Assume that
$\rho_0\in H$, $v\in\bL$ with $\|v\|_\bL\le v_{\max}$, and $\alpha_F\in L^\infty(\Sgex)$ with $\alpha_F\ge0$. Then there exists a unique weak solution in the sense of the preceding definition. Moreover,
\[
\rho\in C([0,T];H),
\]
and there exists $C=C\bigl(\varepsilon_1,v_{\max},\Omega,T, \|\alpha_F\|_{L^\infty(\Sgex)}\bigr)>0$ such that
\begin{align}\label{eq:energy-estimate-final}
\|\rho\|_{L^\infty(0,T;H)}^2
+\varepsilon_1\|\nabla\rho\|_{L^2(0,T;\bH)}^2 +\|\sqrt{\alpha_F}\rho\|_{L^2(\Sgex)}^2 \le C\|\rho_0\|_H^2,
\end{align}
and
\begin{align}\label{eq:dt-estimate}
\|\partial_t\rho\|_{L^2(0,T;V')} \le C\|\rho_0\|_H.
\end{align}
\end{thm}

\begin{proof}
We apply the abstract parabolic existence theorem \cite[Section~9.3, Theorem~9.6]{salsa}. F.a.a. $t\in(0,T)$, define
\begin{align}\label{eq:parabolic-bilinear-form}
\hspace{-2mm}a(t;z,\psi)
\colonequals
\varepsilon_1\int_\Omega\nabla z\cdot\nabla\psi\,dx
-\int_\Omega z\,v(t,\cdot)\cdot\nabla\psi\,dx
+\int_{\Gex}\alpha_F(t,\cdot)z\psi\,dS,
\quad z,\psi\in V.
\end{align}
The weak formulation is
\[
\langle\partial_t\rho(t),\psi\rangle +a(t;\rho(t),\psi)=0
\qquad
\forall\,\psi\in V\text{ and in }(0,T)\text{ a.e.}
\]
We verify the uniform boundedness, weak coercivity, and measurability required by Theorem~9.6 in \cite{salsa}. First, by Hölder's inequality and the trace theorem,
\begin{align*}
|a(t;z,\psi)|
&\le
\varepsilon_1 \|\nabla z\|_\bH \|\nabla\psi\|_\bH
+
v_{\max} \|z\|_H \|\nabla\psi\|_\bH
+
\|\alpha_F\|_{L^\infty(\Sgex)}\|z\|_{L^2(\Gex)} \|\psi\|_{L^2(\Gex)}
\\
&\le
C_a \|z\|_V \|\psi\|_V\qquad\text{ in }(0,T)\text{ a.e.,}
\end{align*}
where $C_a>0$ is independent of $t$. Thus $a(t;\cdot\,,\cdot)$ is uniformly bounded on $V\times V$. Next, since $\alpha_F\ge0$, Young's inequality gives
\begin{align*}
a(t;z,z)&\ge
\varepsilon_1\|\nabla z\|_\bH^2- v_{\max} \|z\|_H
\|\nabla z\|_\bH
\ge
\frac{\varepsilon_1}{2}\|\nabla z\|_\bH^2 - \frac{v_{\max}^2}{2\varepsilon_1}\|z\|_H^2.
\end{align*}
Therefore, choosing $\zeta \colonequals \frac{v_{\max}^2}{2\varepsilon_1} +\frac{\varepsilon_1}{2}$, we obtain
\begin{align}\label{eq:parabolic-weak-coercivity}
a(t;z,z)+\zeta\|z\|_H^2
\ge
\frac{\varepsilon_1}{2}\|z\|_V^2.
\end{align}
Hence $a(t;\cdot\,,\cdot)$ is uniformly weakly coercive. Finally, for fixed $z,\psi\in V$, the map $t\mapsto a(t;z,\psi)$ is measurable by the measurability of $v$ and $\alpha_F$ and Fubini's theorem. Therefore, \cite[Theorem~9.6]{salsa} gives a unique weak solution with
\[
\rho\in L^2(0,T;V),
\qquad
\partial_t\rho\in L^2(0,T;V').
\]
Moreover, $\rho\in C([0,T];H)$ by \cite[Theorem~7.100]{salsa}. We now derive the apriori bounds that will be used in the sequel. Using $\rho(t)\in V$ as a test function f.a.a. $t\in(0,T)$ and the standard identity
\[
\left\langle\partial_t\rho,\rho\right\rangle
=
\frac{1}{2}\frac{d}{dt}\|\rho\|_H^2,
\]
we obtain, f.a.a. $t\in(0,T)$,
\begin{align}\label{eq:L2-energy-identity}
\frac{1}{2}\frac{d}{dt}\|\rho(t)\|_H^2 
+
\varepsilon_1\|\nabla\rho(t)\|_\bH^2
-
\int_\Omega \rho\,v\cdot\nabla\rho\,dx
+
\int_{\Gex}\alpha_F\rho^2\,dS=0.
\end{align}
The absorbing boundary term is dissipative: $\int_{\Gex}\alpha_F\rho^2\,dS\ge0.$ Moreover,
\[
\left|\int_\Omega \rho\,v\cdot\nabla\rho\,dx \right|
\le
v_{\max}\|\rho\|_H \|\nabla\rho\|_\bH
\le
\frac{\varepsilon_1}{2}\|\nabla\rho\|_\bH^2
+
\frac{v_{\max}^2}{2\varepsilon_1} \|\rho\|_H^2.
\]
Consequently,
\begin{align}\label{eq:energy-ineq}
\frac{d}{dt}\|\rho(t)\|_H^2
+
\varepsilon_1\|\nabla\rho(t)\|_\bH^2
+
2\int_{\Gex}\alpha_F\rho^2\,dS
\le
\frac{v_{\max}^2}{\varepsilon_1} \|\rho(t)\|_H^2\qquad\text{ in }(0,T)\text{ a.e.}
\end{align}
Gronwall's lemma, followed by integration of
\eqref{eq:energy-ineq} over $(0,T)$, leads to \eqref{eq:energy-estimate-final}. Finally, from
\[
\langle\partial_t\rho(t),\psi\rangle
=
-a(t;\rho(t),\psi)\qquad\text{ in }(0,T)\text{ a.e.}
\]
and the uniform boundedness of the bilinear form,
\[
\|\partial_t\rho(t)\|_{V'}
\le
C_a\|\rho(t)\|_V\qquad\text{ in }(0,T)\text{ a.e.}
\]
Squaring, integrating in time, and using
\eqref{eq:energy-estimate-final}, we obtain
\eqref{eq:dt-estimate}.
\end{proof}

\subsection{Nonnegativity and uniform boundedness}
\label{subsec:parabolic-bounds}

\begin{lem}[Positivity preservation]\label{lem:positivity-parabolic}
Assume that $\rho_0\ge0$ a.e. in $\Omega$ and $\alpha_F\ge0$ a.e. on $\Sgex$. Let $\rho$ be the weak solution of \eqref{eq:parabolic-linear}, \eqref{eq:parabolic-BC-linear} and \eqref{eq:parabolic-IC-linear}. Then we have
\[
\rho\ge0 \qquad\text{a.e. in }Q_T.
\]
\end{lem}

\begin{proof}
Let $\rho^-\colonequals\max\{-\rho,0\}$. By the Sobolev chain rule \cite[Lemma~7.6]{GT}, $\rho^-\in L^2(0,T;V)$ and $\nabla\rho^-=-\nabla\rho$ a.e. on the set $\{\rho<0\}$. Using $-\rho^-$ as a test function in \eqref{eq:weak-form-linear}, justified in time by the standard Steklov-averaging argument, gives f.a.a.$t\in(0,T)$
\[
\frac{1}{2}\frac{d}{dt}\|\rho^-(t)\|_H^2
+
\varepsilon_1\|\nabla\rho^-(t)\|_\bH^2
-
\int_\Omega\rho^-v\cdot\nabla\rho^-\,dx
+
\int_{\Gex}\alpha_F(\rho^-)^2\,dS=0.
\]
Since $\alpha_F\ge0$ a.e. on $\Sgex$, the boundary term is nonnegative. Moreover,
\[
\left| \int_\Omega\rho^-v\cdot\nabla\rho^-\,dx
\right|
\le
\frac{\varepsilon_1}{2} \|\nabla\rho^-\|_\bH^2
+
\frac{v_{\max}^2}{2\varepsilon_1} \|\rho^-\|_H^2\qquad\text{f.a.a. }t\in(0,T).
\]
Therefore
\[
\frac{d}{dt} \|\rho^-(t)\|_H^2
\le
\frac{v_{\max}^2}{\varepsilon_1} \|\rho^-(t)\|_H^2\qquad\text{f.a.a. }t\in(0,T).
\]
Since $\rho_0\ge0$ holds, one has $\rho^-(0)=0$, and Gronwall's lemma yields $\rho^-\equiv0$. Consequently, $\rho\ge0$ a.e. in $Q_T$.
\end{proof}

We now establish a uniform $L^\infty$ bound for the prescribed drift problem. The argument is carried out directly at the level of the weak solution using the truncations $(\rho-k)_+$. Their spatial admissibility follows from the Sobolev chain rule \cite[Lemma~7.6]{GT} applied to $\rho(t)-k$ for a.e. $t\in(0,T)$, while the time derivative is handled by the standard Steklov-averaging argument. See \cite[Chapter~II, \S1]{DiBenedetto}.

\begin{thm}[Uniform $L^\infty$ bound via De Giorgi]
\label{thm:DG-weak}
Assume $\rho_0\in L^\infty(\Omega)$, $\rho_0\ge0$ a.e. in $\Omega.$ Then the weak solution of Theorem~\ref{thm:weak-existence-linear} satisfies
\[
0\le\rho(t,x)\le K \qquad\text{f.a.a. }(t,x)\in Q_T,
\]
for some $K>0$ independent of the particular prescribed drift
$v$ satisfying
$\|v\|_{L^\infty(Q_T)}\le v_{\max}$.
\end{thm}

\begin{proof}
If $\rho_0=0$ a.e., uniqueness gives $\rho=0$, so there is nothing to prove. We therefore assume $\|\rho_0\|_H>0$. By \eqref{eq:energy-estimate-final},
\begin{equation}\label{eq:L2-bound-DG}
\|\rho\|_{L^2(Q_T)}^2\le E,
\quad
E\colonequals T\exp\left(\frac{v_{\max}^2T}{\eps_1}\right) \|\rho_0\|_H^2.
\end{equation}
For $k\ge0$, set
\[
w_k\colonequals(\rho-k)_+,
\qquad
A(k)\colonequals \{(t,x)\in Q_T:\rho(t,x)>k\}.
\]
F.a.a. $t\in(0,T)$, we also set $A(k,t)\colonequals\{x\in\Omega:\rho(t,x)>k\}$. Then $|A(k)|=\int_0^T|A(k,t)|\,dt$. Since $w_k\in L^2(0,T;V)$ and $\nabla w_k=\chi_{\{\rho>k\}}\nabla\rho$ a.e. in $Q_T$, we may use $w_k$ as a test function in the weak formulation. F.a.a. $\tau\in(0,T)$ this gives
\[
\begin{aligned}
\frac{1}{2}\|w_k(\tau)\|_H^2-\frac{1}{2}\|w_k(0)\|_H^2
&+
\eps_1\int_0^\tau\|\nabla w_k(t)\|_\bH^2\,dt
\\
&+
\int_0^\tau\int_{\Gex}\alpha_F\rho w_k\,dS\,dt
=
\int_0^\tau\int_\Omega\rho v\cdot\nabla w_k\,dx\,dt.
\end{aligned}
\]
The boundary term is nonnegative. On $\{\rho>k\}$, $\rho=k+w_k$, and therefore
\[
\left|\int_\Omega\rho v\cdot\nabla w_k\,dx
\right|
\le
v_{\max}\left(k|A(k,t)|^{1/2}+\|w_k(t)\|_H\right)\|\nabla w_k(t)\|_\bH.
\]
Thus, Young's inequality and Gronwall's lemma yield
\begin{equation}\label{eq:DG-caccioppoli}
\operatorname*{ess\,sup}_{t\in(0,T)}
\|w_k(t)\|_H^2
+
\eps_1\int_0^T\|\nabla w_k(t)\|_\bH^2\,dt
\le
C_1\left(\|w_k(0)\|_H^2+k^2|A(k)|\right),
\end{equation}
where $C_1>0$ is independent of $k$ and of the particular drift. In dimension two we have the parabolic Ladyzhenskaya inequality \cite[Chapter~I, Proposition~3.2]{DiBenedetto}
\[
\begin{aligned}
\|w\|_{L^4(Q_T)}^4
&\le
C_\Omega\left(\operatorname*{ess\,sup}_{t\in(0,T)}
\|w(t)\|_H^2\right)\int_0^T\left(\|\nabla w(t)\|_\bH^2+\|w(t)\|_H^2\right)\,dt
\\
&\le
C_\Omega(1+T)\left(\operatorname*{ess\,sup}_{t\in(0,T)}\|w(t)\|_H^2
+
\int_0^T\|\nabla w(t)\|_\bH^2\,dt\right)^2
\end{aligned}
\]
for $w\in L^\infty(0,T;H) \cap L^2(0,T;V)$. Applying this to $w=w_k$ and using \eqref{eq:DG-caccioppoli} gives
\begin{equation}\label{eq:DG-L4}
\|w_k\|_{L^4(Q_T)}^4
\le
C_2\left(\|w_k(0)\|_H^2+k^2|A(k)|\right)^2\qquad\text{for every }k
\geq 0.
\end{equation}
Let $h>k$. Since $A(h)\subset A(k),$ and on $A(h)$ one has $w_k=(\rho-k)_+\ge h-k>0$, it follows that
\[
(h-k)^4|A(h)| \le \int_{A(h)} w_k^4\,dx\,dt \le \|w_k\|_{L^4(Q_T)}^4.
\]
Combining this with \eqref{eq:DG-L4} yields
\begin{equation}\label{eq:DG-level}
|A(h)| \le \frac{C_2}{(h-k)^4} \left(\|w_k(0)\|_H^2+k^2|A(k)|\right)^2.
\end{equation}
We now choose $K>0$ and define $k_n\colonequals K(1-2^{-n-1})$ for $n\ge0$. Then $k_0=K/2$, $k_n\uparrow K$ as $n\to\infty$, and $k_{n+1}-k_n=2^{-n-2}K$. If we have $K\ge2\,\|\rho_0\|_{L^\infty(\Omega)}$, then $k_n\ge k_0\ge\|\rho_0\|_{L^\infty(\Omega)}$ for every $n$, so that $w_{k_n}(0)=0$. Applying \eqref{eq:DG-level} with $(k,h)=(k_n,k_{n+1})$ gives
\[
|A(k_{n+1})|\le C_4\,16^n\,|A(k_n)|^2.
\]
Setting $Y_n\colonequals|A(k_n)|$, we obtain
\begin{equation}\label{eq:DG-iter}
Y_{n+1}
\le
C_4\,16^nY_n^2.
\end{equation}
By \cite[Chapter~I, Lemma~4.1]{DiBenedetto}, $Y_n\to0$ provided that $Y_0\le 1/(16C_4)$. By Chebyshev's inequality and \eqref{eq:L2-bound-DG},
\[
Y_0 =|A(K/2)|\le\frac{4E}{K^2}.
\]
Thus it is enough to choose
\[
K\ge \max\left\{2\|\rho_0\|_{L^\infty(\Omega)}, 8\sqrt{C_4E}\right\}.
\]
Then $Y_n\to0$ as $n\to\infty$, and since $k_n\uparrow K$ as $n\to\infty$, we find that $|A(K)|=0$. Therefore $\rho\le K$ a.e. in $Q_T$. The lower bound follows from Lemma~\ref{lem:positivity-parabolic}.
\end{proof}

The bound obtained above is an auxiliary bound for the prescribed drift problem and will be used to construct the invariant set for the fixed-point map. The sharper bound $\rho\le\rho_{\max}$ will be proved after the coupling has been closed, using the condition $f(\rho)=0$ for $\rho\ge\rho_{\max}$.

\begin{cor}[Uniform $L^\infty$-bound for the auxiliary density problem]
\label{cor:rho-upperbound}
Assume $\rho_0\in L^\infty(\Omega)$ and $\rho_0\ge0$ a.e. in $\Omega$. Let $E$ be the constant in \eqref{eq:L2-bound-DG}, and let $C_4=C_4(\Omega,\varepsilon_1,v_{\max},T)$ be the constant in \eqref{eq:DG-iter}. Define
\begin{equation}\label{eq:K-star}
K_* \colonequals \max\Bigl\{2\,\|\rho_0\|_{L^\infty(\Omega)},
\,8\sqrt{C_4E}\Bigr\}.
\end{equation}
Then, for every prescribed drift $v\in L^\infty(Q_T;\mathbb R^2)$ satisfying $\|v\|_\bL\le v_{\max}$, the corresponding weak solution satisfies
\[
0\le\rho(t,x)\le K_*
\qquad
\text{f.a.a. }(t,x)\in Q_T.
\]
In particular, $K_*$ depends only on $\varepsilon_1$, $v_{\max}$, $\Omega$, $T$, $\|\rho_0\|_H$, and $\|\rho_0\|_{L^\infty(\Omega)}$, and is independent of the particular prescribed drift.
\end{cor}

\begin{proof}
If $K_*=0$, then $\rho_0=0$ and the unique solution is zero. If $K_*>0$, its definition satisfies the choice of $K$ made in the proof of Theorem~\ref{thm:DG-weak}. Applying that argument with $K=K_*$ gives the upper bound. The lower bound follows from Lemma~\ref{lem:positivity-parabolic}.
\end{proof}

\subsection{Stability with respect to the data}
\label{subsec:parabolic-stability}

When the initial datum $\rho_0$ and the exit coefficient $\alpha_F$ are fixed, we denote by $\mathcal S(v)$ the unique weak solution of the prescribed drift problem corresponding to the drift $v$.

\begin{prop}[Continuous dependence for the prescribed drift problem]
\label{prop:stability-drift}
Let $v_i\in\bL$ satisfy $\|v_i\|_\bL\le v_{\max},$ $i=1,2,$ and let $\alpha_{F,i}\in L^\infty(\Sgex)$ be nonnegative. Let $\rho_i$ be the corresponding weak solutions with initial data $\rho_{0,i}$, and assume that $0\le\rho_2\le K$ a.e. in $Q_T$. Then
\begin{align}\label{eq:parabolic-general-stability}
&\|\rho_1-\rho_2\|_{L^\infty(0,T;H)}^2
+\eps_1
\|\nabla(\rho_1-\rho_2)\|_{L^2(0,T;\bH)}^2
\notag\\
&\qquad\le
C\Bigl(\|\rho_{0,1}-\rho_{0,2}\|_{H}^2
+
\|v_1-v_2\|_{L^2(0,T;\bH)}^2
+
\|\alpha_{F,1}-\alpha_{F,2}\|_{L^2(\Sgex)}^2\Bigr),
\end{align}
where $C=C(\eps_1,v_{\max},K,\Omega,T)>0$ is independent of the particular drifts and exit coefficients. In particular, if the initial datum and the exit coefficient are the same, then
\begin{align}\label{eq:stab-drift}
&\|\rho_1-\rho_2\|_{L^\infty(0,T;H)}^2 
+
\eps_1\|\nabla(\rho_1-\rho_2)\|_{L^2(0,T;\bH)}^2
\le
C\|v_1-v_2\|_{L^2(0,T;\bH)}^2.
\end{align}
Consequently, if $v_n\to v$ strongly in $L^2(0,T;\bH)$ and $\sup_n\|v_n\|_\bL\le v_{\max},$ then $\mathcal S(v_n)\to\mathcal S(v)$ strongly in $L^2(0,T;H)$.
\end{prop}

\begin{proof}
Set $w\colonequals\rho_1-\rho_2$ and $d\colonequals\alpha_{F,1}-\alpha_{F,2}.$ Subtracting the two weak formulations and testing with $w$ gives, f.a.a. $t\in(0,T)$
\begin{align*}
&\frac{1}{2}\frac{d}{dt}\|w\|_{H}^2
+
\eps_1\|\nabla w\|_{\bH}^2
+
\int_{\Gex}\alpha_{F,1}w^2\,dS\\
&\qquad
=
\int_\Omega wv_1\cdot\nabla w+\rho_2(v_1-v_2)\cdot\nabla w\,dx-\int_{\Gex}d\,\rho_2w\,dS.
\end{align*}
The first two terms on the right are estimated by the Cauchy--Schwarz and Young inequalities, using $\|v_1\|_\bL\le v_{\max}$ and
$0\le\rho_2\le K$. For the boundary term, the same bound holds for the Sobolev trace of $\rho_2$ on $\Sgex$. Hence, by the trace inequality and Young's inequality,
\[
\left|\int_{\Gex}d\,\rho_2w\,dS\right|
\le
K\|d\|_{L^2(\Gex)}\|w\|_{L^2(\Gex)}
\le
\frac{\eps_1}{4}\|\nabla w\|_{\bH}^2
+
C\|w\|_{H}^2+C\|d\|_{L^2(\Gex)}^2.
\]
Since $\alpha_{F,1}\ge0$, the boundary term on the left is nonnegative. Therefore
\begin{align}\label{eq:parabolic-difference-differential}
\frac{d}{dt}\|w\|_{H}^2+\eps_1\|\nabla w\|_{\bH}^2
\le
C\|w\|_{H}^2+ C\|v_1-v_2\|_{\bH}^2+ C\|d\|_{L^2(\Gex)}^2.
\end{align}
Gronwall's lemma gives
\[
\|w\|_{L^\infty(0,T;H)}^2
\le
C\left(\|w(0)\|_{H}^2+\|v_1-v_2\|_{L^2(0,T;\bH)}^2 +\|d\|_{L^2(\Sgex)}^2\right).
\]
Integrating \eqref{eq:parabolic-difference-differential} in time gives the corresponding gradient estimate and proves \eqref{eq:parabolic-general-stability}. The special case \eqref{eq:stab-drift} follows by taking $\rho_{0,1}=\rho_{0,2}$ and $\alpha_{F,1}=\alpha_{F,2}$.
\end{proof}

\section{Fixed-point argument and proof of the main theorem}
\label{sec:fixed-point}

In this section we close the coupling and prove Theorem~\ref{thm:main} by a Schauder fixed-point argument. Let $X\colonequals L^2(0,T;H)$ and define
\begin{align}\label{eq:K}
\mathcal K \colonequals \left\{\rho\in X:\ 0\le\rho\le K_*\text{ a.e. in }Q_T\right\}.
\end{align}
The set $\mathcal K$ is nonempty, closed, convex, and bounded in $X$. For $\bar\rho\in\mathcal K$, the coupled map is constructed through
\[
\bar\rho
\ \xrightarrow{\ \Phi\ }\
\bar\phi
\ \xrightarrow{\ v_\eta\ }\
\bar v_\eta
\ \xrightarrow{\ \mathcal S\ }\
\rho=\mathcal F(\bar\rho),
\]
where $\Phi$ and $\mathcal S$ are the elliptic and parabolic solution operators introduced in Lemma~\ref{lem:measurability} and at the beginning of Section~\ref{subsec:parabolic-stability}, respectively. A fixed point of $\mathcal F$ therefore gives a density for which the input and output of this procedure coincide.

\begin{lem}[Well-definedness of the coupled map]
\label{lem:F-well-defined}
The map $\mathcal F:\mathcal K\to\mathcal K$ is well defined.
\end{lem}

\begin{proof}
Let $\bar\rho\in\mathcal K$. By Theorem~\ref{thm:linear-wellposed}, Proposition~\ref{prop:Hopf-Cole-correspondence}, and Lemma~\ref{lem:measurability} the function
\[
\bar\phi(t)=\Phi(\bar\rho(t))
\]
is well defined f.a.a. $t\in(0,T)$ and belongs to $L^\infty(0,T;V)$. For $\eta>0$ define
\begin{align}\label{eq:drift-from-phi-eta}
\bar v_\eta \colonequals -f(\bar\rho) \frac{\nabla\bar\phi} {\sqrt{|\nabla\bar\phi|^2+\eta^2}}.
\end{align}
Then we have $\bar v_\eta\in\bL$ with $\|\bar v_\eta\|_\bL
\le v_{\max}$ so that $\rho
\colonequals
\mathcal S(\bar v_\eta)$ is the unique weak solution of the prescribed drift problem with the fixed initial datum $\rho_0$ and exit coefficient $\alpha_F$. By Lemma~\ref{lem:positivity-parabolic} and Corollary~\ref{cor:rho-upperbound}, $0\le\rho\le K_*$ a.e. in $Q_T.$
Thus $\rho\in\mathcal K$, and we set $\mathcal F(\bar\rho)\colonequals\rho$.
\end{proof}

\begin{prop}[Continuity of the coupled map]
\label{prop:F-continuous}
If $\bar\rho_n\to\bar\rho$ strongly in $L^2(Q_T),$ with $\bar\rho_n,\bar\rho\in\mathcal K$, then
\[
\mathcal F(\bar\rho_n) \to\mathcal F(\bar\rho)
\qquad \text{strongly in }X.
\]
\end{prop}

\begin{proof}
Set $\bar\phi_n\colonequals\Phi(\bar\rho_n)$ and $\bar\phi\colonequals\Phi(\bar\rho)$. Let $\bar v_{\eta,n}$ and $\bar v_\eta$ be the corresponding
drifts. By Theorem~\ref{thm:lipschitz-phi} we have $\|\bar\phi_n-\bar\phi\|_{L^2(0,T;V)} \le L_\phi\|\bar\rho_n-\bar\rho\|_{L^2(0,T;H)} \longrightarrow0.$ Using $|G_\eta|\le1$, $\operatorname{Lip}(G_\eta)=1/\eta$, and the Lipschitz continuity of $f$, we obtain
\[
\begin{aligned}
\|\bar v_{\eta,n}-\bar v_\eta\|_{L^2(0,T;\bH)}
&\le
L_f \|\bar\rho_n-\bar\rho\|_{L^2(0,T;H)}+
\frac{v_{\max}}{\eta} \|\nabla(\bar\phi_n-\bar\phi)\|_{L^2(0,T;\bH)}
\\
&\le
\left(L_f+\frac{v_{\max}}{\eta}L_\phi\right) \|\bar\rho_n-\bar\rho\|_{L^2(0,T;H)}.
\end{aligned}
\]
Hence, $\bar v_{\eta,n}\to\bar v_\eta$ strongly in $L^2(0,T;\bH)$. Proposition~\ref{prop:stability-drift} for the parabolic solution operator then gives
\[
\mathcal F(\bar\rho_n) = \mathcal S(\bar v_{\eta,n})
\longrightarrow
\mathcal S(\bar v_\eta) = \mathcal F(\bar\rho)
\qquad \text{strongly in } X.
\]
\end{proof}

\begin{prop}[Relative compactness]
\label{prop:F-compact}
The set $\mathcal F(\mathcal K)$ is relatively compact in
$X$.
\end{prop}

\begin{proof}
Let $\rho=\mathcal F(\bar\rho)$ with $\bar\rho\in\mathcal K$. Since the corresponding drift satisfies $\|\bar v_\eta\|_\bL \le v_{\max},$ the estimates of Section~\ref{sec:parabolic} give, uniformly in $\bar\rho$,
\[
\|\partial_t\rho\|_{L^2(0,T;V')}+\|\rho\|_{L^2(0,T;V)}\le C.
\]
Since $V\Subset H \hookrightarrow V',$ the Aubin--Lions--Simon compactness theorem \cite{Simon1986} gives the conclusion.
\end{proof}

\begin{lem}[Exact preservation of the jam-density bound at a coupled fixed point]
\label{lem:jam-invariance}
Let $(\rho,\phi)$ satisfy the coupled system in the sense that $\phi(t)=\Phi(\rho(t))$ f.a.a. $t\in(0,T)$ and $\rho$ is the weak solution of \eqref{eq:parabolic-linear}, \eqref{eq:parabolic-BC-linear}, and \eqref{eq:parabolic-IC-linear} with drift $v_\eta=-f(\rho)\nabla\phi/\sqrt{|\nabla\phi|^2+\eta^2}$. If $0\le\rho_0\le\rho_{\max} $ a.e. in $\Omega$, then $0\le\rho\le\rho_{\max}$ a.e. in $Q_T$.
\end{lem}

\begin{proof}
The lower bound is given by Lemma~\ref{lem:positivity-parabolic}. Set $q\colonequals(\rho-\rho_{\max})_+.$ The usual Steklov-averaging argument justifies the use of $q$ as a test function. F.a.a. $\tau\in(0,T)$,
\begin{align*}
\frac{1}{2}\|q(\tau)\|_H^2
&+
\varepsilon_1\int_0^\tau\|\nabla q(t)\|_\bH^2\,dt
+
\int_0^\tau\int_{\Gex}\alpha_F\rho q\,dS\,dt
=
\int_0^\tau\int_\Omega \rho v_\eta\cdot\nabla q\,dx\,dt.
\end{align*}
Now $\nabla q$ is supported in $\{\rho>\rho_{\max}\}$. By Assumption~\ref{ass:f}, $f(\rho)=0$ on this set, and therefore $v_\eta=0$ there. Hence the right-hand side vanishes. The boundary term is nonnegative, because we have $\alpha_F\ge0$, $\rho\ge0$, and $q\ge0$. Since $q(0)=0$, it follows that $q\equiv0.$ Thus $\rho\le\rho_{\max}$ a.e. in $Q_T$.
\end{proof}

\begin{thm}[Fixed point and coupled solution]
\label{thm:fp-existence}
There exists $\rho^*\in\mathcal K$ such that $\rho^*=\mathcal F(\rho^*).$ Setting $\phi^*(t)\colonequals\Phi(\rho^*(t))$ and defining 
\[
v_\eta^*\colonequals -f(\rho^*)\,\frac{\nabla\phi^*} {\sqrt{|\nabla\phi^*|^2+\eta^2}},
\]
the pair $(\rho^*,\phi^*)$ is a coupled weak solution and satisfies $0\le\rho^*\le\rho_{\max}$ a.e. in $Q_T.$ Moreover,
\[
\rho^*\in C([0,T];H),
\qquad
\phi^*\in C([0,T];V)\cap L^\infty(Q_T),
\]
and, with $\sigma^*\colonequals\min\{1,s^*\}$, $\phi^*\in C([0,T];C^{0,\alpha}(\overline\Omega))$ for all $0<\alpha<\sigma^*$.
\end{thm}

\begin{proof}
By Lemma~\ref{lem:F-well-defined} and Propositions~\ref{prop:F-continuous}--\ref{prop:F-compact}, $\mathcal F$ is a continuous compact self-map of the nonempty, closed, convex set $\mathcal K\subset X$. Schauder's theorem therefore gives $\rho^*\in\mathcal K$ such that $\rho^*=\mathcal F(\rho^*)$. By construction, $\phi^*=\Phi(\rho^*)$ solves the regularized eikonal problem and $\rho^*=\mathcal S(v_\eta^*)$ solves the parabolic problem. Lemma~\ref{lem:jam-invariance} gives $0\le\rho^*\le\rho_{\max}$ a.e. in $Q_T.$ The parabolic energy regularity gives $\rho^*\in C([0,T];H)$. Corollary~\ref{cor:potential-time-continuity} and Lemma~\ref{lem:uniform-lower} then yield $ \phi^*\in C([0,T];H^1(\Omega))\cap L^\infty(Q_T),$ while Corollary~\ref{cor:potential-holder-time} gives continuity in time with values in $C^{0,\alpha}(\overline\Omega)$ for every $0<\alpha<\sigma^*$.
\end{proof}

\begin{rem}[Mass balance and exit capacity]
\label{rem:mass-balance-fixed-point}
For the coupled solution, \eqref{eq:mass-balance-int} gives
\[
\int_\Omega\rho^*(t,x)\,dx = \int_\Omega\rho_0(x)\,dx - \int_0^t\int_{\Gex}
\alpha_F(s,x)\rho^*(s,x)\,dS\,ds\qquad\text{for every }t\in[0,T].
\]
Moreover, the invariant bound also holds for the Sobolev trace, and therefore
\[
0\le \alpha_F\rho^* \le \rho_{\max}\alpha_F
\qquad\text{a.e. on }\Sgex.
\]
Thus the total mass is nonincreasing. If $\alpha_F=F_{\max}/\rho_{\max}$ holds, then
\[
0\le\alpha_F\rho^*\le F_{\max}
\qquad\text{a.e. on }\Sgex.
\]
Hence $F_{\max}$ is an upper bound for the local outgoing flux, rather than a prescribed flux.
\hfill$\Diamond$
\end{rem}

\subsection{Continuous dependence and uniqueness}
\label{subsec:coupled-uniqueness}

Uniqueness for related strongly regularized Hughes type models on smooth domains is already available in \cite{HerzogPietschmannWinkler2023}. In the present polygonal setting, we obtain a global quantitative stability estimate in the present weak energy class. The key elliptic input is the $H^1$ Lipschitz estimate of Theorem~\ref{thm:lipschitz-phi}, in particular, the argument does not use the angle dependent fractional regularity of the potential.

\begin{thm}[Global stability and uniqueness of the coupled solution]
\label{thm:coupled-uniqueness}
Assume \cref{ass:geometry,ass:f}, and let $\rho_{0,i}\in L^\infty(\Omega)$ satisfy $0\le\rho_{0,i}\le\rho_{\max}$ a.e. in $\Omega$, $i=1,2$. Let $(\rho_i,\phi_i)$, $i=1,2$, be coupled weak solutions corresponding to initial densities $\rho_{0,i}$ and nonnegative exit coefficients $\alpha_{F,i}\in L^\infty(\Sgex)$, while all remaining
data are the same. Then there exists a positive constant $C=C(\eps_1,v_{\max},\rho_{\max},\eta,L_f,L_\phi,\Omega,T)$ where $L_f\colonequals\|f'\|_{L^\infty(0,\infty)},$ such that 
\begin{align}\label{eq:coupled-stability}
&\|\rho_1-\rho_2\|_{L^\infty(0,T;H)}^2
+
\eps_1
\|\nabla(\rho_1-\rho_2)\|_{L^2(0,T;\bH)}^2
+
\|\phi_1-\phi_2\|_{C([0,T];V)}^2
\notag\\
&\qquad\le
C\left(\|\rho_{0,1}-\rho_{0,2}\|_H^2 
+
\|\alpha_{F,1}-\alpha_{F,2}\|_{L^2(\Sgex)}^2\right).
\end{align}
In particular, for fixed $\alpha_F$ the solution corresponding to a
given initial density is unique and depends continuously on the initial
density.
\end{thm}

\begin{proof}
Set $w\colonequals\rho_1-\rho_2,$ $ d\colonequals\alpha_{F,1}-\alpha_{F,2},$ and let $v_i$ denote the corresponding coupled drifts. By Theorem~\ref{thm:lipschitz-phi}, Lemma~\ref{lem:Lip-Geta}, and the Lipschitz continuity of $f$,
\[
\begin{aligned}
\|v_1(t)-v_2(t)\|_\bH
&\le
L_f\|w(t)\|_H + \frac{v_{\max}}{\eta} \|\nabla(\phi_1(t)-\phi_2(t))\|_\bH\le C_\eta\|w(t)\|_H,
\end{aligned}
\]
where $C_\eta\colonequals L_f+(v_{\max}L_\phi/\eta).$ By Lemma~\ref{lem:jam-invariance} we have $0\le\rho_i\le\rho_{\max}$ and we may therefore apply the differential estimate \eqref{eq:parabolic-difference-differential} with $K=\rho_{\max}$. Using the preceding drift estimate gives
\[
\frac{d}{dt}\|w\|_H^2+\eps_1\|\nabla w\|_\bH^2
\le
C\|w\|_H^2 + C\|d\|_{L^2(\Gex)}^2.
\]
Gronwall's lemma and integration in time yield
\[
\|w\|_{L^\infty(0,T;H)}^2
+
\eps_1\|\nabla w\|_{L^2(0,T;\bH)}^2
\le
C\left(\|w(0)\|_H^2+\|d\|_{L^2(\Sgex)}^2\right).
\]
Finally, by Theorem~\ref{thm:lipschitz-phi},
\[
\|\phi_1(t)-\phi_2(t)\|_V
\le
L_\phi\|\rho_1(t)-\rho_2(t)\|_H
\qquad
\forall t\in[0,T],
\]
where the inequality extends from \enquote{f.a.a. $t$} to \enquote{for all $t$} by the time continuity of the two solutions. This gives  the potential term in \eqref{eq:coupled-stability}. If $\rho_{0,1}=\rho_{0,2}$ and $\alpha_{F,1}=\alpha_{F,2}$, the right-hand side vanishes. Hence $\rho_1=\rho_2$, and uniqueness of the eikonal problem gives $\phi_1=\phi_2$.
\end{proof}

Combining Theorem~\ref{thm:fp-existence} with
Theorem~\ref{thm:coupled-uniqueness} completes the proof of Theorem~\ref{thm:main}.

\section{Other polygon
geometries and conclusions}
\label{sec:conclusions}

\paragraph{\textbf{Other polygonal geometries.}}

The convex polygonal setting is chosen to isolate the loss of elliptic regularity caused by genuine exit--wall junctions. Pure convex corners do not restrict regularity below $H^2$, whereas obtuse mixed junctions may already prevent global $H^2$-regularity. Thus convexity retains the singular behaviour associated with the mixed boundary conditions. For fixed positive regularization parameters, the weak well-posedness result also extends to bounded connected nonconvex polygonal Lipschitz domains, with the same assumptions on the data and boundary partition, but with possibly reduced spatial regularity. For example, the reentrant corner of a standard L-shaped domain contributes the exponent $1/3$ at an exit--wall junction and $2/3$ when both adjacent sides are walls, see \cite[Theorems~4.4.4.13 and~1.4.5.3]{Grisvard1985}. Accordingly, assuming no other corner imposes a smaller exponent, the regularity assertions $u,\phi\in L^\infty(0,T;H^{1+s}(\Omega))$, $v_\eta\in L^2(0,T;H^s(\Omega;\mathbb R^2))$, and $\phi\in C([0,T];C^{0,\alpha}(\overline\Omega))$ remain valid for every $0<s,\alpha<1/3$ in the exit--wall configuration, and for every $0<s,\alpha<2/3$ when both sides meeting at the reentrant corner are walls.

\paragraph{\textbf{Conclusions.}}

The present paper studies the fully regularized coupling on a bounded convex polygon $\Omega\subset\mathbb R^2$ whose exit and wall parts consist of complete polygonal sides. The potential satisfies a Dirichlet condition on $\Gex$ and a Neumann condition on $\Gwa$, while the density satisfies a no-flux condition on the walls and a density-proportional absorbing condition on the exits, with a prescribed space--time dependent absorption coefficient. The key estimate needed for the coupling is an $H^1$ stability estimate for the density-to-potential map. Using the Hopf--Cole transformation and a weighted identity for the difference of two potentials, we obtain Lipschitz dependence from $L^2(\Om)$ to $H^1(\Om)$ directly at the energy level. This part of the argument does not rely on the finer polygonal regularity. Moreover, once the parabolic problem provides continuity of $\rho$ in $L^2(\Om)$, we also get continuity of the potential in time with values in $C^{0,\alpha}(\overline{\Om})$ for the admissible exponent $\alpha$. For a prescribed bounded drift, the density equation is treated by parabolic energy methods. What is needed for the fixed-point construction is a bound that does not depend on the particular frozen drift. This is provided by the parabolic energy estimate and a De Giorgi argument. At the fixed point, the congestion condition $f(\rho)=0$ for $\rho\ge\rho_{\max}$ yields the sharper invariant region $0\leq \rho \leq \rho_{\max}$ a.e. in $Q_T$. Finally, the same $H^1$ stability estimate for the potential can then be combined with the parabolic difference estimate to obtain quantitative continuous dependence on the initial density and the absorption coefficient. Uniqueness follows immediately when the data agree.

\section*{Acknowledgements.}

\noindent
The first author is supported by the Interreg project \emph{Validated Simulation of People Flows and Infection Risks for Designing Safe Events and Spaces}, which is funded by the European Union.

\printbibliography

\end{document}